\documentclass[10pt,letterpaper]{article}
\usepackage[hmargin=.92in,vmargin=.89in,headheight=15pt]{geometry}
\usepackage{amsmath,amssymb,amsthm}
\usepackage{microtype}
\usepackage[hidelinks]{hyperref}
\hypersetup{pdftitle={Strong fixed points of random permutations},pdfauthor={Charles Burnette}}
\newtheorem*{transfer}{Theorem A}
\newtheorem*{stopping}{Theorem B}
\newtheorem{theorem}{Theorem}[section]
\newtheorem{proposition}[theorem]{Proposition}
\newtheorem{corollary}[theorem]{Corollary}
\newcommand{\Sn}{\mathfrak S_n}
\newcommand{\sfix}{\mathsf{SFix}}
\newcommand{\A}{\mathcal A}
\newcommand{\Pn}{\mathbb P_n}
\newcommand{\En}{\mathbb E_n}
\newcommand{\stir}[2]{\genfrac{\{}{\}}{0pt}{}{#1}{#2}}
\newcommand{\C}{\mathbb C}
\newcommand{\eps}{\varepsilon}

\allowdisplaybreaks[2]
\title{Strong fixed points of random permutations}

\author{Charles Burnette\\Department of Mathematics\\Xavier University of Louisiana\\
New Orleans, LA 70125\\\texttt{cburnet2@xula.edu}}
\date{}
\begin{document}
\setlength{\abovedisplayskip}{4.75pt plus 2pt minus 3pt}
\setlength{\belowdisplayskip}{4.75pt plus 2pt minus 3pt}
\setlength{\abovedisplayshortskip}{1.5pt plus 2pt}
\setlength{\belowdisplayshortskip}{4pt plus 2pt minus 2pt}
\maketitle

\begin{abstract}
Let $I_n$ count the strong fixed points of a permutation of $[n]$. We give two approximations to the distribution of $I_n$ over uniform random permutations. First we expand its probability generating polynomial in reciprocal falling factorials. Numbering the terms from zero, we show that the partial sum through index $J$ is itself a probability generating polynomial for $0\le J<n$. The choice of $J=\lfloor n/2\rfloor$ minimizes the total variation distance for $n\ge8$ and the absolute error in the probability of having no strong fixed points for $n\ge9$. The least term in the coefficient $\ell^1$ norm has index $\lceil n/2\rceil$ for $n\ge11$. All three bounds are sharp. We estimate the remainder by counting compositions with two parts nearly equal to half the sum. More generally, let $X=\sum_{i\ge1}f(i)z^i$, where $f(i)>0$ and $f(i+1)/f(i)\sim bi^\theta$ for some $b,\theta>0$. For $G$ real analytic at zero we determine which partial sums of the expansion of $[z^M]G(X)$ give the least absolute error for all sufficiently large $M$.

An integral for the factorial moments of $I_n$ leads to a second approximation, the number of points of a Poisson point process in a random interval. For each fixed $s$, both approximations give the expansion of $\mathbb P(I_n=s)$ to all orders in $1/n$. Truncating at $\lfloor n/2\rfloor$ gives a total variation distance of order $2^{-n}n^{-1/2}$ for odd $n$ and $2^{-n}n^{-3/2}$ for even $n$. For the count in the random interval it is $(2\pi^2/3^{n+1})(1-18/n+O(n^{-2}))$.
\end{abstract}

\noindent\textbf{Keywords.} Strong fixed point, splitter, factorial moment, asymptotic expansion, least term, exponential integral, Poisson point process.\\
\textbf{2020 Mathematics Subject Classification.} 05A05, 05A16, 41A60.

\section{Introduction}

Let $\Sn$ be the set of permutations of $[n]=\{1,\ldots,n\}$, and write each $\pi\in\Sn$ in one-line notation as $\pi(1)\pi(2)\cdots\pi(n)$. An integer $i\in[n]$ is a \textit{strong fixed point} of $\pi\in\Sn$ if $\pi(j)<\pi(i)$ for $j<i$ and $\pi(j)>\pi(i)$ for $j>i$. Wilf also affectionately referred to strong fixed points as \emph{splitters} in his analysis of the quicksort algorithm \cite[Section~2.2]{wilf}. Indeed, $\pi(i)=i$ and the entries on either side of $i$ may be sorted independently.

Write $\sfix(\pi)$ for the set of strong fixed points of $\pi$ and put $I_n=|\sfix(\pi)|$. We choose $\pi$ uniformly at random from $\Sn$ and use $\Pn$ and $\En$ for the associated probability measure and expectation operator. Let $a_n$ and $b_n$ count the permutations of $[n]$ having no strong fixed points and at least one strong fixed point, respectively.

Strong fixed points of permutations appear in several meaningful combinatorial contexts. Kitaev and Zhang \cite{kz} obtained the distribution of $I_n$ in their work on mesh patterns. Furtheremore, the isolated vertices of the permutation graph for $\pi$ are precisely the strong fixed points of $\pi$. See G\"urerk, I\c{s}lak and Y{\i}ld{\i}z \cite{giy}.

In the classical theory of random mappings, the number of ordinary fixed points of a random permutation converges in distribution to a Poisson random variable of intensity one. For strong fixed points, Strehl \cite{strehl} showed that $\En I_n\sim2/n$. Hence $I_n$ converges in probability to zero. Its limiting distribution thus gives no information about the relative frequencies of the positive values of $I_n$. However, as we shall see throughout this paper, $I_n$ still exhibits asymptotically Poisson behavior after a suitable rescaling.

For each fixed $s\ge2$ a Poisson random variable with mean $\En I_n$ takes the value $s$ with probability asymptotic to $2^s/(s!\,n^s)$. The corresponding probability for $I_n$ is asymptotic to $(s+1)/n^s$. More generally, we have
\[
              n!\Pn(I_n=s)\sim(s+1)(n-s)!                          \tag{1.1}
\]
uniformly for $0\le s\le K(n)$ whenever $K(n)=o(n)$.

To prove (1.1) we bound the number of permutations of $[n]$ having exactly $s$ strong fixed points as follows.
\[
 (s+1)a_{n-s}\le n!\Pn(I_n=s)\le n!\Pn(I_n\ge s)
                  \le (1+o(1))(s+1)(n-s)!.
\]
For the lower bound, take the first $i$ and last $s-i$ positions as the only strong fixed points. Each of the $s+1$ choices of $i$ leaves $a_{n-s}$ ways to fill the middle, and the classes are disjoint since $s<n$.

For the upper bound, imagine a lattice path in $\mathbb{R}^n$ where we start at the origin of the $n$-cube and change the coordinates from 0 to 1 in the order $\pi(1),\ldots,\pi(n)$. The path shares its $i$th edge with the identity path precisely when $\pi([i-1])=[i-1]$ and $\pi(i)=i$, i.e., when $i$ is a strong fixed point. Thus $n!\Pn(I_n\ge s)$ counts the paths sharing at least $s$ edges with the identity path, and the last inequality follows from Fill and Pemantle \cite[Lemma~2.2]{fp}.

By (2.13), $a_{n-s}\sim(n-s)!$ uniformly since $n-K(n)\to\infty$. This proves (1.1). Moreover, given $I_n=s$, the strong fixed points form the union of an initial and a terminal segment, either possibly empty, with probability tending to one. Conditional on this event, all $s+1$ divisions between the two ends are equally likely.

This symmetry suggests counting points on either side of the origin in a Poisson point process of intensity one on the real line. Let $T$ be the $(n+1)$st arrival time in a second, independent Poisson process of rate one and let $\xi,\eta$ be the next two interarrival times. For fixed $r>0$ the numbers of points of the first process in $(-r\xi,0)$ and $(0,r\eta)$ are independent. Each takes the value $j$ with probability $\frac1{j!}\int_0^\infty e^{-(1+r)x}(rx)^j\,dx=r^j/(1+r)^{j+1}$. Thus the probability of $i$ points on the left and $s-i$ on the right is $r^s/(1+r)^{s+2}$ for $0\le i\le s$.

The density $t^ne^{-t}/n!$ of $T$ gives $\mathbb E T^{-j}=(n-j)!/n!$ for $0\le j\le n$. With $r=1/T$ the probability of each division is therefore asymptotic to $(n-s)!/n!$ for fixed $s$, in agreement with (1.1).

If $j$ entries lie between two prescribed strong fixed points, we may arrange them in $j!$ ways. These factorials suggest a choice of scale. The integral for the factorial moments in Section~5.3 involves the Cauchy principal value
\[
 Q(t)=\operatorname{PV}\int_0^\infty\frac{e^{-x}}{t-x}\,dx
     =e^{-t}\operatorname{Ei}(t)\sim\sum_{j\ge0}\frac{j!}{t^{j+1}}
                  \qquad(t\to\infty).
\]
Indeed, the coefficient of $t^{-j-1}$ in the formal expansion of $1/(t-x)$ is $x^j$, and $\int_0^\infty x^je^{-x}\,dx=j!$.

We therefore replace $1/T$ by $R(T)$, where $R(t)=\max\{0,Q(t)\}$. Let $Z_n^*$ count the points of the first process in $(-\xi R(T),\eta R(T))$. Given $T$, the counts on either side of zero are independent geometric random variables of mean $R(T)$. Thus the conditional distribution of $Z_n^*$ is negative binomial of shape two and mean $2R(T)$. If $R(T)=0$ both counts vanish.

For each fixed $s$, $\mathbb P(Z_n^*=s)$ and $\Pn(I_n=s)$ agree to all orders in $1/n$. In fact the total variation distance between the distributions of $Z_n^*$ and $I_n$ is asymptotic to $2\pi^2/3^{n+1}$ (Theorem~5.5). Adding a nonzero constant multiple of $e^{-t}$ to $Q(t)$ leaves its expansion unchanged but increases the order of the distance to $2^{-n}$ (see the remark following the theorem).

Truncating an expansion in reciprocal falling factorials gives another approximation. Put $P_n(u)=\En u^{I_n}$ and, for a power series $H(u)=\sum_i h_i u^i$ with absolutely summable coefficients, put $\|H\|=\sum_i|h_i|$. By convolution, $\|H_1H_2\|\le\|H_1\|\|H_2\|$ for any two such series. Write $[z^j]H(z)$ for the coefficient of $z^j$ in $H(z)$. Put $(x)_0=1$ and $(x)_j=x(x-1)\cdots(x-j+1)$ for $j\ge1$. Let $F(z)=\sum_{j\ge0}j!z^j$, a formal power series, and put
\[
 \sum_{j\ge0}\Phi_j(u)z^j=\frac1{(1+(1-u)zF(z))^2},\qquad
 S_{n,J}(u)=\sum_{j=0}^J\frac{\Phi_j(u)}{(n)_j}\quad(0\le J\le n).
\]
We approximate $\Pn(I_n=k)$ by $[u^k]S_{n,J}$. The polynomials $\Phi_j$ are independent of $n$. Although some of their coefficients are negative, for $J<n$ the coefficients of $S_{n,J}$ form a probability distribution on $\{0,\ldots,J\}$ (Proposition~3.3). Its total variation distance from the distribution of $I_n$ is $\frac12\|P_n-S_{n,J}\|$.

For each fixed $J$ this distance is $O_J(n^{-J-1})$ (Theorem~3.2). In view of (1.1), the relative error in approximating $\Pn(I_n=k)$ is then $O_J(n^{k-J-1})$ for $0\le k\le J$. The implied constant may depend on $J$, so this estimate leaves open how many terms to take for a given $n$. The norm of a term measures the distance between consecutive partial sums. To decide which of the two is closer to $P_n$ we must estimate the remainder.

For $n\ge11$ the term $\Phi_j(u)/(n)_j$ of least norm has index $j=\lceil n/2\rceil$. We include it for even $n$ and omit it for odd $n$, since $\|P_n-S_{n,J}\|$ is least at $J=\lfloor n/2\rfloor$ for every $n\ge8$. The same choice of $J$ minimizes the absolute error in $P_n(0)$ for $n\ge9$ (Theorem~4.1).

The reason for stopping halfway through the expansion can be seen from the gaps between strong fixed points. Prescribe $s$ positions in $[n]$ as strong fixed points. The \emph{gaps} are the $s+1$ intervals before, between and after the prescribed positions. We allow empty intervals and take $[n]$ as the sole gap if $s=0$. The entries in each gap are a rearrangement of its positions. If the prescribed points are to be the \emph{only} strong fixed points, we must fill each gap with a permutation free of strong fixed points. A gap of length $j$ then admits $a_j$ fillings. If we merely \emph{mark} the prescribed points and allow further strong fixed points, all $j!$ fillings are possible.

Multiply the numbers of fillings over the gaps and sum over the choices of the $s$ positions. With $a_j$ fillings per gap of length $j$ we count each permutation with exactly $s$ strong fixed points once, giving $n!\Pn(I_n=s)$. With $j!$ fillings we count a permutation with $h$ strong fixed points $\binom hs$ times, once for each choice of marks. The sum is therefore $n!$ times the binomial moment $\En\binom{I_n}{s}$.

Give each mark weight $u-1$. Summing over the choices of marks gives $(1+(u-1))^h=u^h$. Adding one to each of the $s+1$ gap lengths gives a composition of $n+1$. At most one part can exceed half the sum. By Theorem~A below, the compositions with such a part contribute $n!S_{n,\lfloor n/2\rfloor}(u)$ to $n!P_n(u)$. The leading contribution to the error comes from compositions with two parts nearly equal to half the sum.

Put $f(i)=(i-1)!$ for $i\ge1$ and write
\[
 X=X(z)=\sum_{i\ge1} f(i)z^i=zF(z),\qquad X_q=X_q(z)=\sum_{i=1}^q f(i)z^i,\qquad X_0=0.
\]
For $G$ analytic at the origin the differentiation rule of Bender \cite[Theorem~1]{bender} and Borinsky \cite[Theorem~32]{borinsky} gives, for fixed $J$,
\[
 [z^M]G(X)=\sum_{s=0}^J f(M-s)[z^s]G'(X)+O_{G,J}(f(M-J-1)).
\]
We shall take all the terms with $s<M/2$ and expand the error itself. The first derivative of $G$ enters when we distinguish a single large part of a composition and the second when we distinguish two.

\begin{transfer}
Let $f(1),f(2),\ldots$ be positive numbers such that $f(i+1)/f(i)\sim b i^\theta$, where $b,\theta>0$, and form $X$ and $X_q$ as above with these weights. Let $G(t)=\sum_{m\ge0}\gamma_mt^m$, where the $\gamma_m$ are scalars or polynomials in $u$ satisfying $\|\gamma_m\|\le CD^m$ for some $C>0$ and $D\ge1$. For a scalar we take $\|\gamma_m\|=|\gamma_m|$. For $M=2q+\delta\ge1$, $\delta=0,1$, we have
\[
 [z^M]G(X)-\sum_{0\le s<M/2} f(M-s)[z^s]G'(X)=[z^M]G(X_q).
\]
For the truncated series let $\delta$ be any fixed nonnegative integer. For each fixed positive integer $L$ and $q\ge L$ we have in the coefficient norm, as $q\to\infty$,
\[
 [z^{2q+\delta}]G(X_q)=\sum_{\substack{i,j\ge0\\i+j<L}}
 f(q-i)f(q-j)[z^{\delta+i+j}]\frac{G''(X)}2
                  +O_{f,C,D,\delta,L}\big(f(q)^2q^{-\theta L}\big).
\]
\end{transfer}

We prove Theorem~A in Section~3.2. For real coefficients, Theorem~B in Section~3.3 determines the best partial sums for all sufficiently large $M$. When two successive errors have opposite signs and are asymptotically equal in absolute value, the signs of the first two nonzero coefficients of $G''(X)$ decide between them, unless $G$ is quadratic. In particular, for each fixed $p\ge2$, the best places to stop in the expansions of $\Pn(I_n=p)$ and $\En[(I_n)_p]$ eventually differ by one term when $n-p$ is even and agree when $n-p$ is odd (Corollary~3.4).

Returning to $f(i)=(i-1)!$, take $G(t)=t/(1+(1-u)t)$ and $M=n+1=2q+\delta$, $\delta=0,1$. Theorem~A gives
\[
 \frac{n!}{f(q)^2}\big(P_n-S_{n,\lfloor n/2\rfloor}\big)
 =\begin{cases}
     u-1+O(q^{-1}),&n=2q-1,\\
     3(u-1)^2+O(q^{-1}),&n=2q .
   \end{cases}
\]
For odd $n$ the leading term comes from $(q,q)$. For even $n$ it comes from the three arrangements of $q,q,1$. Since $\|u-1\|=2$ and $\|(u-1)^2\|=4$, Stirling's formula gives a total variation distance asymptotic to $2^{-n}\sqrt{2\pi/n}$ for odd $n$ and to $6\cdot2^{-n}\sqrt{\pi}\,(2/n)^{3/2}$ for even $n$. In Section~4 we use explicit bounds for the errors to decide where to stop.

Since $b_n/n!=1-P_n(0)$, we may put $u=0$ and reexpand in powers of $1/n$ to obtain
\[
 \frac{b_n}{n!}=\frac2n-\frac1{n^2}+\frac1{n^3}+\frac9{n^4}
   +\frac{59}{n^5}+\frac{474}{n^6}+O(n^{-7}).                       \tag{1.2}
\]
Kote\v{s}ovec recorded many more of these coefficients in the OEIS \cite[A006932, A052186, A256168]{oeis}. The coefficients of positive powers of $1/n$ in A256168 have the opposite signs, since that entry pertains to $a_n/n!$.

In Section~2 we give an insertion proof of two recurrences for $a_n$ and express the probabilities and factorial moments as sums over partitions. In Section~3.4 we relate the expansion of the individual probabilities for fixed $J$ to work of Monteil and Nurligareev \cite{mn}. In Section~5 we obtain successive corrections to Kote\v{s}ovec's estimate for the coefficients in (1.2). We also derive an integral for $\sum_{n\ge0}P_n(u)z^n$ directly from the gaps. Differentiation with respect to $u$ at $u=1$ gives integrals for the factorial moments. We use them to estimate the error in the Poisson point process approximation and to recover (3.2) and (3.9).

\section{Exact enumeration and generating functions}

Let $\mathcal F$ be the class of all permutations, including the empty permutation. Denote by $\A$ and $\mathcal B$ the subclasses consisting of permutations having no strong fixed points and at least one strong fixed point, respectively. Thus
\[
         \A_n=\{\pi\in\Sn:\sfix(\pi)=\varnothing\},\qquad
         \mathcal B_n=\Sn\setminus\A_n,
\]
and $|\A_n|=a_n$, $|\mathcal B_n|=b_n$. In particular $a_0=1$ and $b_0=0$. Define the counting polynomial
\[
                  m_n(u)=\sum_{\pi\in\Sn}u^{|\sfix(\pi)|}=n!\En u^{I_n}.
\]
The sequences $a_n$ and $b_n$ are A052186 and A006932, respectively, in the OEIS \cite{oeis}. For $n\ge1$ the coefficient of $u^{n-1}$ in $m_n(u)$ is zero, since a permutation fixing $n-1$ points is the identity. For $0\le s\le n-2$, reversing the first $n-s$ entries of the identity leaves precisely the last $s$ positions as strong fixed points.

For permutations $\sigma$ and $\tau$ of lengths $i$ and $j$, respectively, let $\sigma\oplus\tau$ be the permutation obtained by appending $\tau(1)+i,\ldots,\tau(j)+i$ to $\sigma$. A \emph{cut} after $i$ means that $\pi([i])=[i]$. We allow cuts at 0 and $n$. By definition, $i$ is a strong fixed point if and only if there are cuts immediately before and after it.

Let $\mathcal Z$ consist of the permutation of length one. We use the symbolic method of Flajolet and Sedgewick \cite[Sections~I.2 and II.2]{fs}, writing $+$ for disjoint union, $\times$ for Cartesian product and $\operatorname{SEQ}$ for the class of finite sequences, including the empty sequence. The size of a permutation is its length. If $k$ is the least strong fixed point of $\pi$, then
\[
                    \pi=\sigma\oplus1\oplus\tau,
       \qquad \sigma\in\A_{k-1},\quad \tau\in\mathfrak S_{n-k}.
\]
Conversely, every such direct sum has least strong fixed point $k$. Thus
\[
             \mathcal F=\A+\mathcal B,\qquad
             \mathcal B\simeq\A\times\mathcal Z\times\mathcal F.
\]
The entries to the left of $k$ are $1,\ldots,k-1$ in some order and those to the right are $k+1,\ldots,n$. Thus no choice of labels is needed in Gessel's recurrence \cite[Exercise~1.128(b)]{stanley},
\[
 b_n=n!-a_n=\sum_{k=1}^n(n-k)!\,a_{k-1}.                            \tag{2.1}
\]
Let $A(z)=\sum_{n\geq0}a_nz^n$ and $B(z)=\sum_{n\geq0}b_nz^n$. The two class identities give $F=A+B$ and $B=zAF$. Consequently
\[
        A=\frac{F}{1+zF},\qquad B=\frac{zF^2}{1+zF}.                \tag{2.2}
\]
These ordinary generating functions are formal power series. See also Baril \cite[Theorem 1]{baril}, Kitaev and Zhang \cite[Theorem~1.1]{kz} and G\"urerk, I\c{s}lak and Y{\i}ld{\i}z \cite[Proposition~5.3]{giy}.

Now apply the same decomposition to $\tau$ until there are no more strong fixed points. We obtain
\begin{align*}
       \mathcal F&\simeq\A\times\operatorname{SEQ}(\mathcal Z\times\A),\\
       \mathcal B&\simeq\A\times\operatorname{SEQ}_{\ge1}(\mathcal Z\times\A).
\end{align*}
Each factor $\mathcal Z\times\A$ consists of a strong fixed point and the gap following it. Thus the sequence has length $I_n$, even when some gaps are empty.

\subsection{Two ways of inserting the largest entry}

We insert $n$ into a permutation of $[n-1]$ to obtain one with no strong fixed points. We sort the shorter permutations by their smallest strong fixed point for (2.3) and by their largest for (2.4), treating those with none separately.

\begin{theorem}
For every positive integer $n$,
\begin{align}
 a_n&=(n-1)a_{n-1}+\sum_{k=1}^{n-1}k(n-1-k)!\,a_{k-1},              \tag{2.3}\\
 a_n&=(n-2)a_{n-1}+\sum_{k=0}^{n-1}a_ka_{n-1-k}
                     +\sum_{k=0}^{n-2}a_ka_{n-2-k}.                \tag{2.4}
\end{align}
Here and below, an empty sum is zero.
\end{theorem}

\begin{proof}
Delete $n$ from $\pi\in\A_n$ and call the resulting permutation $\widehat\pi$. We cannot put $n$ back at the end, since $n$ would be a strong fixed point. In any other slot $n$ forms an inversion with every entry to its right and with none to its left. Thus if $\widehat\pi\in\A_{n-1}$, any of the first $n-1$ slots will do. If the smallest strong fixed point of $\widehat\pi$ is $k$, we must put $n$ before $k$, in one of the first $k$ slots. This destroys all the strong fixed points at once. There are $a_{k-1}(n-1-k)!$ choices for $\widehat\pi$, proving (2.3).

Now count the permissible insertions into $\widehat\pi\in\mathcal B_{n-1}$ a second time. If $j$ is the \emph{largest} strong fixed point of $\widehat\pi$, then $\widehat\pi=\sigma\oplus1\oplus\tau$, where $\sigma\in\mathfrak S_{j-1}$ and $\tau\in\A_{n-1-j}$. Inserting $n$ immediately before $j$ leaves the strong fixed points of $\sigma$ intact, so this insertion is permissible precisely when $\sigma\in\A_{j-1}$. This gives $a_{j-1}a_{n-1-j}$ choices.

There remain the first $j-1$ slots. If we make a permissible insertion of $n$ in one of them, $j$ moves to position $j+1$ and at least one entry of $\sigma$ intervenes between $n$ and $j$. The first $j$ entries are $n$ and the entries of $\sigma$. Replacing $n$ by $j$ in this initial segment gives a member $\rho$ of $\A_j$. Indeed, only $n$ forms an inversion with an entry outside the segment, and it already forms an inversion with the last entry of $\sigma$. Conversely, replace $j$ in $\rho\in\A_j$ by $n$, append $j$, and then append $\tau$ with each entry increased by $j$. The inversions within $\rho$ and $\tau$ persist, and $n$ forms an inversion with the appended $j$. Since $j$ cannot occur last in $\rho$, this insertion is in one of the first $j-1$ slots. This gives $a_ja_{n-1-j}$ choices, also correct for $j=1$ since $a_1=0$. Consequently
\[
 \sum_{k=1}^{n-1}k(n-1-k)!\,a_{k-1}
       =\sum_{j=1}^{n-1}(a_j+a_{j-1})a_{n-1-j}.                   \tag{2.5}
\]
The terms involving $a_{j-1}$ give the second convolution in (2.4) upon putting $k=j-1$. For $n\geq2$, inserting $n$ at the beginning of a permutation with no strong fixed points supplies the missing term $a_0a_{n-1}$ in the first convolution. The $n-2$ interior slots account for $(n-2)a_{n-1}$. For $n=1$ the second convolution is empty and (2.4) follows from $a_0=1$ and $a_1=0$.
\end{proof}

Both of the above recurrences appeared originally (without proof) in the OEIS. Michael Somos recorded (2.4) in 2006 in \cite[A052186]{oeis}. See also Martin and Kearney \cite{mk}.

\subsection{Specifying and marking strong fixed points}

Let $S=\{i_1,\ldots,i_s\}\subseteq[n]$, where $0\le s\le n$ and $i_1<\cdots<i_s$. Put $i_0=0$, $i_{s+1}=n+1$ and $g_j=i_{j+1}-i_j-1$ for $0\le j\le s$. If $S\subseteq\sfix(\pi)$, the cuts on either side of each prescribed point force the $j$th gap to contain the values $i_j+1,\ldots,i_{j+1}-1$ in some order. No inversion joins a gap to its complement. Thus a position in a gap is a strong fixed point of $\pi$ if and only if it is a strong fixed point within the gap. Hence
\[
 \#\{\pi\in\Sn:\sfix(\pi)=S\}=\prod_{j=0}^s a_{g_j},\qquad
 \#\{\pi\in\Sn:S\subseteq\sfix(\pi)\}=\prod_{j=0}^s g_j! .
\]
See also the shared edge count in Fill and Pemantle \cite[(4) of the preprint]{fp}. As $S$ ranges over the $s$-subsets of $[n]$, the gap lengths range once over the nonnegative solutions of $g_0+\cdots+g_s=n-s$. With one factor of $A$ or $F$ for each gap we obtain
\begin{align}
 n!\Pn(I_n=s)&=[z^{n-s}]A^{s+1},                                   \tag{2.6}\\
 n!\En\binom{I_n}{s}&=[z^{n-s}]F^{s+1}.                            \tag{2.7}
\end{align}

G\"urerk, I\c{s}lak and Y{\i}ld{\i}z use the same gaps in Proposition~5.2 of the second version of their preprint \cite{giy}. The summands in their (6) and hence in their Theorem~5.2 require a normalization. Write $p_j=a_j/j!$ for the probability that a permutation of $[j]$ has no strong fixed points. The contribution of $S$ to $\Pn(I_n=s)$ is
\[
                 \frac{\prod_{j=0}^s g_j!}{n!}\prod_{j=0}^s p_{g_j}.
\]
The reciprocal multinomial coefficient $\prod_{j=0}^s g_j!/n!$ is the probability that every position in $S$ is a strong fixed point. Given this event, the gaps are filled independently and uniformly, so $\prod_{j=0}^s p_{g_j}$ is the conditional probability that there are no others.

Multiply (2.6) by $u^s$ and (2.7) by $(u-1)^s$. Summing over $s$ gives $m_n(u)$ in either case, by the binomial theorem for (2.7). Multiplying by $z^n$ and summing over $n$ gives the distribution formula of Kitaev and Zhang \cite[Theorem~1.1]{kz},
\[
 \sum_{n\geq0}n!z^n\En u^{I_n}=\frac{A}{1-uzA}
                              =\frac{F}{1+(1-u)zF}.                \tag{2.8}
\]

Geoffrey Critzer recorded a form of (2.8) in 2012 \cite[A145878]{oeis}. Let $\mathcal D$ be the ordinary generating function for nonempty indecomposable permutations, that is, those with no interior cut. Cutting at every interior cut gives a unique sequence of indecomposable permutations. Thus $F=1/(1-\mathcal D)$, and (2.8) becomes $1/(1-\mathcal D+z-uz)$.

To write (2.6) and (2.7) as sums over partitions, observe that $g_j+1=i_{j+1}-i_j$. Thus the first $s$ partial sums of the composition $(g_0+1,\ldots,g_s+1)$ of $n+1$ recover $S$. Rearrange the parts in weakly decreasing order to get a partition $\lambda\vdash n+1$. If $d_j=d_j(\lambda)$ is the multiplicity of $j$ and $\ell(\lambda)=\sum_jd_j=s+1$, then $(s+1)!/\prod_jd_j!$ compositions give $\lambda$. A part of size $j$ contributes $a_{j-1}$ in (2.6) and $(j-1)!$ in (2.7). The extra factor $s!$ in (2.10) orders the marks, since $(I_n)_s=s!\binom{I_n}s$. Hence
\begin{align}
 \Pn(I_n=s)&=\frac{(s+1)!}{n!}
 \sum_{\substack{\lambda\vdash n+1\\ \ell(\lambda)=s+1}}
 \prod_{j=1}^{n+1}\frac{a_{j-1}^{d_j}}{d_j!},\tag{2.9}\\
 \En[(I_n)_s]&=\frac{s!(s+1)!}{n!}
 \sum_{\substack{\lambda\vdash n+1\\ \ell(\lambda)=s+1}}
 \prod_{j=1}^{n+1}\frac{((j-1)!)^{d_j}}{d_j!}.\tag{2.10}
\end{align}
A part of size two makes a summand in (2.9) zero, since $a_1=0$. If each mark has weight $-1$, the sum over all choices of marks on a permutation with $h$ strong fixed points is $(1-1)^h$. Only permutations with no strong fixed points contribute, so
\[
 a_n=\sum_{\lambda\vdash n+1}(-1)^{\ell(\lambda)-1}\ell(\lambda)!
       \prod_{j=1}^{n+1}\frac{((j-1)!)^{d_j}}{d_j!}.\tag{2.11}
\]

We shall use the elementary inequality
\[
                  \sum_{i=0}^m\binom mi^{-1}\le\frac83<3
                  \qquad(m\ge0).\tag{2.12}
\]
For $m\le2$ the inequality follows at once. For $m\ge3$ remove the first two and last two terms. Each remaining denominator is at least $\binom m2$, so the sum is at most
\[
        2+\frac2m+\frac{m-3}{\binom m2}
            =\frac83-\frac{2(m-3)(m-4)}{3m(m-1)}.
\]
For $n\ge1$, (2.1) and $a_i\le i!$ give
\[
       \frac{b_n}{n!}\le\frac1n\sum_{i=0}^{n-1}\binom{n-1}i^{-1}
                     \le\frac8{3n}.\tag{2.13}
\]
Thus $a_n\sim n!$.

\section{Asymptotic enumeration}

It is a little easier to count permutations with $p$ marked strong fixed points than those with precisely $p$ strong fixed points. The unrestricted gaps in (2.7) contribute the known factorials, whereas (2.6) requires the coefficients of $A$.

\subsection{Counting permutations with marked points}

For integers $n,p\geq0$ let $\mu_{n,p}=[v^p]m_n(1+v)/n!=\En\binom{I_n}{p}$ and write $\mu_n=\mu_{n,1}$. Thus $\mu_{n,0}=1$ and $\mu_{n,p}=0$ if $p>n$. In the case $p=1$ we have, for $n\geq1$,
\[
 \mu_n=\frac1{n!}\sum_{i=1}^n(i-1)!(n-i)!
       =\frac1n\sum_{j=0}^{n-1}\binom{n-1}{j}^{-1}.                 \tag{3.1}
\]
Indeed, marking $i$ leaves two unrestricted gaps of lengths $i-1$ and $n-i$. Strehl \cite{strehl} gave (3.1), the recurrence for $\mu_n$ below and the estimate $\mu_n\sim2/n$. See also \cite[Corollaries 6.1 and 6.2]{giy}. The numbers $n!\mu_{n,p}$ form the convolution triangle of the factorials, with row $n+1$ and column $p+1$ in \cite[A084938]{oeis}. By (2.7) the generating function for this column is $(zF)^{p+1}$.

\begin{proposition}
For $n,p\geq1$,
\[
           \mu_{n,p}=\frac{\mu_{n-1,p}}{p+1}
                             +\frac{\mu_{n-1,p-1}}n.              \tag{3.2}
\]
In particular $\mu_n=\tfrac12\mu_{n-1}+1/n$ and $\mu_0=0$.
\end{proposition}
\begin{proof}
If $p>n$ both sides vanish. Otherwise mark $p$ strong fixed points and distinguish one of the $p+1$ gaps. Record the entries in each gap in their relative order.

If the distinguished gap is nonempty, delete its largest entry. The resulting list describes a permutation of $[n-1]$ with $p$ marks. A gap of length $g$ has $g+1$ slots for inserting a new largest entry. The $p+1$ gaps contain $n-1-p$ entries, giving $n$ slots in all. Choosing the slot also distinguishes the gap.

If the distinguished gap is empty, omit it. The remaining $p$ gaps specify a permutation of $[n-1]$ with $p-1$ marks. There are $p+1$ places in the list to restore the distinguished empty gap. Thus
\[
 (p+1)n!\mu_{n,p}=n(n-1)!\mu_{n-1,p}+(p+1)(n-1)!\mu_{n-1,p-1}.
\]
Dividing by $(p+1)n!$ gives (3.2).
\end{proof}

Put $\mathcal J_p(z)=\sum_{n\ge0}\mu_{n,p}z^n$. Since $\mu_{n,0}=1$, summation of (3.2) after multiplication by $z^n$ gives, for $|z|<1$,
\[
 \mathcal J_0(z)=\frac1{1-z},\qquad
 \mathcal J_p(z)=\frac1{1-z/(p+1)}\int_0^z \mathcal J_{p-1}(t)\,dt\quad(p\ge1).
\]

\subsection{Proof of Theorem A}

In Sections~3.2 and 3.3 we allow any weights $f(i)$ satisfying the ratio hypothesis of Theorem~A.

\begin{proof}
Give a composition $i_1+\cdots+i_m=M$ with positive parts the weight $\gamma_m f(i_1)\cdots f(i_m)$. The sum of the weights is $[z^M]G(X)$. At most one part can exceed $M/2$. If the other parts sum to $s<M/2$, there are $m$ places for the part $M-s$. Summing over $m$ gives the contribution
\[
                       f(M-s)[z^s]G'(X).
\]
The remaining compositions have all their parts at most $\lfloor M/2\rfloor$, so their total weight is $[z^M]G(X_q)$.

For the second assertion write $M=2q+\delta$, where $\delta$ is now any fixed nonnegative integer. We may suppose $b=1$, since replacing $f(i)$ by $b^{-i}f(i)$ multiplies each weight by $b^{-M}$ and changes the error bound by the fixed factor $b^\delta$ upon rescaling. The constants in the estimates below may depend on $f$.

We shall use one estimate several times. Put $x_q=(3/q)^\theta$. For fixed integers $r\ge0$ and $k\ge1$,
\[
       \sum_{k\le s\le3q/4}(s+1) f(s+r)x_q^s=O_{r,k}(q^{-\theta k}).       \tag{3.3}
\]
Indeed, $\log(f(i+1)/f(i))=\theta\log i+o(1)$. The sum of the errors through $i=s+r-1$ is $o(s)$, so by Stirling's formula
$f(s+r)^{1/\theta}=(s/e)^s e^{o(s)}$. Hence $f(s+r)\le C_r(10s/(9e))^{\theta s}$ for a constant $C_r$. Since $10s/(3eq)\le5/(2e)<1$ in the sum, its $s$th term is at most
\[
 C_r(s+1)\left(\frac{10s}{3eq}\right)^{\theta k}
               \left(\frac5{2e}\right)^{\theta(s-k)}.
\]
After removing the factor $q^{-\theta k}$ we have a summable bound independent of $q$, proving (3.3). Also, for all sufficiently large $q$,
\[
        f(q-i)\le f(q)x_q^i\qquad(0\le i\le q/2),
\]
since $f(j+1)/f(j)\ge(q/3)^\theta$ for $q/2\le j<q$. Pairing $i$ with $q-i$ and using (3.3) with $r=0$ gives
\[
       \sum_{i=k}^{q-k} f(i)f(q-i)=O_k(f(q)q^{-\theta k}).           \tag{3.4}
\]

We record a consequence for the derivatives of $G$. Put $\omega_s=[z^s](1-2DX)^{-1}$. For $s\ge2$, by (3.4) with $k=1$,
\[
 \frac{\omega_s}{f(s)}
 =2D+\frac{2D}{f(s)}\sum_{i=1}^{s-1} f(i)\omega_{s-i}
 \le 2D+O_D(s^{-\theta})\max_{1\le i<s}\frac{\omega_i}{f(i)}.
\]
Once the multiplier of the maximum is at most $1/2$, the ratios are bounded by the larger of $4D$ and the preceding maximum. Thus $\omega_s=O_D(f(s))$. In degree $m$ the coefficients of $G'$ and $G''$ have norms $O_{C,D}((2D)^m)$. Hence the coefficients of $z^s$ in $G'(X)$ and $G''(X)$ have norms $O_{C,D}(\omega_s)=O_{C,D}(f(s))$ for $s\ge1$.

We now distinguish the parts exceeding $3q/4$. Put
\[
        P=X_{\lfloor3q/4\rfloor},\qquad U=X_q-P,\qquad x=x_q,\qquad T=f(q)x^q.
\]
Take $q>4\max\{\delta,L\}$. Three parts exceeding $3q/4$ would already sum to more than $M$. Separating the compositions according as they have zero, one or two such parts gives
\[
 [z^M]G(X_q)=[z^M]\left(G(P)+UG'(P)+\frac{U^2}2G''(P)\right).
\]
By (3.3), $P(x)=O(q^{-\theta})$, whereas $T=(3/e)^{\theta q}e^{o(q)}$ grows exponentially. The terms $f(i)x^i$ increase for $3q/4<i\le q$ when $q$ is large, so $U(x)\le\lceil q/4\rceil T\le qT$. Since $DP(x)<1$ for large $q$, we may replace the coefficients $\gamma_m$ by $CD^m$, evaluate at $x$ and divide by $x^M$ to bound the coefficient norm. For $G(P)+UG'(P)$ this gives, after division by $f(q)^2$,
\[
 \frac{Cx^{-\delta}}{T^2}\left(\frac1{1-DP(x)}+
                     \frac{DU(x)}{(1-DP(x))^2}\right)
       =O_{C,D,\delta}(q^{1+\theta\delta}/T).
\]
This is exponentially small.

Write the two distinguished parts in order as $q-i,q-j$, where $0\le i,j<q/4$. The remaining sum is $\delta+i+j<\delta+q/2<3q/4$, so we may use $X$ in place of $P$ in $G''(P)$. Each ordered pair gives
\[
                f(q-i)f(q-j)[z^{\delta+i+j}]\frac{G''(X)}2.
\]
With $r$ other parts we have $(r+2)(r+1)/2=\binom{r+2}2$ choices for the positions of the pair, even if $i=j$. For $s=i+j$ there are at most $s+1$ pairs, and $f(q-i)f(q-j)\le f(q)^2x_q^s$. By the bound on the coefficients of $G''(X)$, the contribution from $s\ge L$, divided by $f(q)^2$, is at most a constant times
\[
          \sum_{L\le s<q/2}(s+1) f(s+\delta)x_q^s=O_{\delta,L}(q^{-\theta L})
\]
by (3.3). This proves Theorem~A.
\end{proof}

Restoring $b$ leaves (3.4) unchanged, since both sides acquire the factor $b^q$. For later use, let $J$ be fixed. By (3.4) with $k=J+1$ and the bound for the coefficients of $G'(X)$, the terms with $J<s<M/2$ in Theorem~A contribute $O(f(M)M^{-\theta(J+1)})=O(f(M-J-1))$. For $q=\lfloor M/2\rfloor$ the contribution $[z^M]G(X_q)$ is $O(f(q)^2)$, which is smaller still, since $f(q)^2/f(M)=2^{-\theta M}e^{o(M)}$. Thus
\[
 [z^M]G(X)=\sum_{s=0}^J f(M-s)[z^s]G'(X)+O_{f,C,D,J}(f(M-J-1)).       \tag{3.5}
\]

\subsection{Where to stop for real coefficients}

Let $f$ and $G$ be as in Theorem~A, with real $\gamma_m$. Put
\[
 T_j=f(M-j)[z^j]G'(X),\qquad
 E_J=[z^M]G(X)-\sum_{j=0}^J T_j\qquad(0\le J<M).
\]
For a constant or linear $G$ every $E_J$ is zero. Otherwise let $d+2$ be the least $m\ge2$ with $\gamma_m\ne0$. If we distinguish two parts of a composition of nonzero weight, at least $d$ parts remain. Their sum is at least $d$, which accounts for the shift in the following result.

\begin{stopping}
Suppose $G$ has a nonlinear term. Put $H_s=[z^s]G''(X)/2$ and write $M=2q+d+\varepsilon$, where $\varepsilon=0,1$. Put $J_*=M-q-1$. For all sufficiently large $M$, depending on $f$ and $G$, the indices minimizing $|E_J|$ are as follows.
\begin{enumerate}
\item If $\varepsilon=1$, the unique best index is $J_*$.
\item If $\varepsilon=0$ and $G$ is quadratic, the two best indices are $J_*$ and $J_*+1$.
\item If $\varepsilon=0$ and $G$ is not quadratic, let $\ell$ be the least positive integer with $H_{d+\ell}\ne0$. The unique best index is $J_*$ if $H_dH_{d+\ell}<0$ and $J_*+1$ if $H_dH_{d+\ell}>0$.
\end{enumerate}
\end{stopping}

\begin{proof}
We have $H_s=0$ for $s<d$ and $H_d=\binom{d+2}2\gamma_{d+2}f(1)^d$. If $d=0$ and $G$ is not quadratic, the least positive degree in $G''$ is also the least positive degree in $G''(X)$, since $[z]X=f(1)>0$. If $d>0$, applying (3.5) to $G''/2$ with $J=d-1$ gives $H_s\sim dH_d f(s-d+1)/f(1)$, so again $\ell$ exists.

Put $R=E_{J_*}$. Since $M-J_*=q+1$, the sum through $J_*$ distinguishes a part greater than $q$. Two such parts would leave at most $d-1$ for the others. Thus any part greater than $q$ in a composition of nonzero weight is unique, and $R=[z^M]G(X_q)$. Theorem~A with $\delta=d+\varepsilon$ gives $R=O(f(q)^2)$. Also, by (3.5) applied to $G'$ with $J=d$,
\[
                  [z^j]G'(X)\sim 2H_d f(j-d).
\]
Thus beyond a fixed index the $T_j$ have the same strict sign and the errors are strictly monotone, since $E_{J+1}-E_J=-T_{J+1}$. No earlier partial sum can be best for large $M$. Indeed, for each such $J$ let $k>J$ be least with $[z^k]G'(X)\ne0$. By (3.5) through index $k$ we have $E_J=T_k+E_k=T_k+O(f(M-k-1))\sim T_k$, and $f(M-k)/f(q)^2\to\infty$.

If $\varepsilon=1$, both $T_{J_*}$ and $T_{J_*+1}$ are asymptotic to $2H_d f(q)f(q+1)$. Since $f(q+1)/f(q)\to\infty$, each exceeds $2|R|$ in absolute value. Thus the neighboring errors $R+T_{J_*}$ and $R-T_{J_*+1}$ have opposite signs and both exceed $|R|$ in absolute value. Monotonicity now gives the unique minimum at $J_*$.

If $\varepsilon=0$, put $T=T_{J_*+1}=T_{q+d}$. Then $R\sim H_d f(q)^2$ and $T\sim2H_d f(q)^2$. Thus $R$ and $R-T$ have opposite signs, and we need only compare their absolute values. For a quadratic $G$, $T=2R$ exactly.

In the remaining case $T$ distinguishes a part equal to $q$. A part larger than $q$ together with this part would leave at most $d-1$ for the others. Thus $T$ counts each composition in $R$ once for each part equal to $q$. In $2R-T$ those with two such parts cancel and the others count at most twice.

Again distinguish the parts exceeding $3q/4$. With $\delta=d$ and $L=\ell+1$ the bounds for the omitted terms in the proof of Theorem~A need only be doubled. The contribution of the pair $q-i,q-j$ to $2R-T$ is $f(q-i)f(q-j)H_{d+i+j}$ if just one of $i,j$ is positive and twice this if both are positive. Since $H_{d+s}=0$ for $0<s<\ell$, the first nonzero contribution comes from $i+j=\ell$. The two pairs $(0,\ell),(\ell,0)$ count once apiece and the other $\ell-1$ pairs twice apiece, giving $2\ell$ in all.

Put $w=(bq^\theta)^{-\ell}$. Since $f(q-i)/f(q)\sim(bq^\theta)^{-i}$ for each fixed $i$, we get $2R-T\sim2\ell H_{d+\ell}f(q)^2w$. Hence
\[
        R^2-(R-T)^2=T(2R-T)\sim4\ell H_d H_{d+\ell} f(q)^4 w,
\]
so $|E_{J_*}|<|E_{J_*+1}|$ if $H_dH_{d+\ell}<0$, with the reverse inequality if $H_dH_{d+\ell}>0$.
\end{proof}

\subsection{An expansion in reciprocal falling factorials}

For the rest of the paper $f(i)=(i-1)!$ and $X=zF$. Differentiating $w/(1+(1-u)zw)$ with respect to $w$ and then putting $w=F$ gives the generating function for the $\Phi_j$ of the introduction. By (2.2),
\[
      \sum_{j\geq0}\Phi_j(u)z^j
       =\frac1{(1+(1-u)zF)^2}
       =\frac{(1-zA)^2}{(1-uzA)^2}.                                \tag{3.6}
\]

\begin{theorem}
For each fixed nonnegative integer $J$,
\[
      \left\|P_n(u)-\sum_{j=0}^J\frac{\Phi_j(u)}{(n)_j}
                               \right\|=O_J(n^{-J-1}).           \tag{3.7}
\]
In particular, for fixed nonnegative integers $p$ and $L$,
\begin{align}
 [u^p]P_n(u)&=(p+1)\sum_{j=0}^{L}
          \frac{[z^j]A^p(1-zA)^2}{(n)_{p+j}}+O_{p,L}(n^{-p-L-1}),
                                                                    \tag{3.8}\\
 p![v^p]P_n(1+v)&=(p+1)!\sum_{j=0}^{L}
          \frac{[z^j]F^p}{(n)_{p+j}}+O_{p,L}(n^{-p-L-1}).           \tag{3.9}
\end{align}
\end{theorem}

\begin{proof}
Put $M=n+1$ in (3.5) and divide by $n!$. We get
\[
 \frac{[z^{n+1}]G(X)}{n!}
   =\sum_{s=0}^J\frac{[z^s]G'(X)}{(n)_s}+O_{C,D,J}(n^{-J-1}).
\]
Take $G(t)=t/(1+(1-u)t)$. By (2.8) the left hand side is $P_n(u)$, and by (3.6) we have $[z^s]G'(X)=\Phi_s(u)$. This proves (3.7). For (3.8) put $J=p+L$ and use $[u^p]\Phi_s=(p+1)[z^{s-p}]A^p(1-zA)^2$ for $s\ge p$, with $[u^p]\Phi_s=0$ for $s<p$.

For (3.9) take $G(t)=t^{p+1}$ and again put $J=p+L$. By (2.7) the left hand side is now $\mu_{n,p}$, whereas $G'(X)=(p+1)z^p F^p$. Multiplication by $p!$ converts the binomial moment to the factorial moment.
\end{proof}

There is another way of obtaining (3.8). Give a permutation of length $n$ size $N=n+1$. Deleting its $p$ strong fixed points leaves a sequence of $p+1$ gap permutations without strong fixed points. A gap of length $g$ has size $g+1$, so the sizes add to $(n-p)+(p+1)=N$. We recover the permutation by inserting a singleton between consecutive gaps. On adjoining the empty sequence we get, by (2.2),
\[
                       1+X=\frac1{1-zA}.
\]
Thus the sequence theorem of Monteil and Nurligareev \cite[Theorem~6.1, (30)]{mn} applies. Their growth conditions \cite[Definition~2.4]{mn} follow from $f(i+1)/f(i)=i$ and (3.4). For $p+1$ components the term with shift $k$ is
\[
          (p+1)[z^k]\big((zA)^p(1-zA)^2\big)\frac{f(N-k)}{f(N)}.
\]
For $k=p+j$ the factorial ratio is $1/(n)_{p+j}$, giving (3.8). To deduce (3.7), put $e_p=[u^p](P_n-S_{n,J})$. For $p>J$ we have $e_p=\Pn(I_n=p)\ge0$, since $\deg S_{n,J}\le J$. Also $\sum_p e_p=0$, since $P_n(1)=S_{n,J}(1)=1$. Hence
\[
               \sum_{p>J}|e_p|=-\sum_{p=0}^J e_p\le\sum_{p=0}^J|e_p|.
\]
Taking $L=J-p$ in (3.8) bounds each of $e_0,\ldots,e_J$ by $O_J(n^{-J-1})$. This proves (3.7) for fixed $J$. In Section~4 we shall need the error when $J=\lfloor n/2\rfloor$.

Since $A=1+z^2+3z^3+O(z^4)$, (3.8) gives
\[
 \frac{\Pn(I_n=p)}{p+1}
  =\frac1{(n)_p}-\frac2{(n)_{p+1}}+\frac{p+1}{(n)_{p+2}}
                 +\frac{p-2}{(n)_{p+3}}+O_p(n^{-p-4}).            \tag{3.10}
\]

For $j\ge1$ at least one coefficient of $\Phi_j$ is negative, since $[u^j]\Phi_j=j+1$ and $\Phi_j(1)=0$. Nevertheless we have the following result.

\begin{proposition}
For $0\le J<n$, $S_{n,J}$ is a probability generating polynomial. For $J=n\ge1$ its coefficient of $u^{n-1}$ is $-n/n!$.
\end{proposition}
\begin{proof}
Put $d=n-J$ and $F_{\ge d}(z)=\sum_{r\ge d}r!z^r$. In the product of (3.6) and $F_{\ge d}$, the coefficient of $z^n$ is $\sum_{j=0}^J(n-j)!\Phi_j(u)=n!S_{n,J}(u)$. Thus
\[
 n![u^p]S_{n,J}=(p+1)[z^{n-p}]A^p(1-zA)^2F_{\ge d}.
\]
Suppose $d\ge1$. The coefficients of $(1-zA)^2F_{\ge d}$ below degree $d$ vanish. For $r\ge\max(d,2)$ we can drop the nonnegative term $z^2A^2F_{\ge d}$ and replace $F_{\ge d}$ by $F$ in $-2zAF_{\ge d}$. The coefficient of $z^r$ is therefore at least
\[
             r!-2[z^{r-1}]AF=r!-2b_r
\]
by (2.1). To see that $2b_r\le r!$ for $r\ge2$, replace each entry $i$ by $r+1-i$. This interchanges the permutations having an entry in no inversion and those having an entry in an inversion with every other entry. The two classes are disjoint. No entry can have both properties, and two entries with the respective properties would have to form both an inversion and a noninversion. In particular $a_r\ge r!/2$ for $r\ge2$.

For $r=d=1$ the coefficient is one. Since $A$ has nonnegative coefficients and $S_{n,J}(1)=1$, this proves the first assertion. For $d=0$ and $p=n-1$ the formula gives $n(1-2)=-n$, since $a_1=0$.
\end{proof}

We now compare the truncations of (3.8) and (3.9) that minimize the absolute error. In each case $0\le L\le n-p$ and the last denominator is $(n)_{p+L}$.

\begin{corollary}
Fix $p\ge1$. For all sufficiently large $n$, the absolute error in (3.8) is minimized uniquely at
\[
                          L=\left\lfloor\frac{n-p-1}2\right\rfloor.
\]
For fixed $p\ge2$ and all sufficiently large $n$, the unique minimizing index in (3.9) is $L=\lfloor(n-p)/2\rfloor$. For the mean, $L=n/2-1$ gives the exact value when $n\ge2$ is even. When $n\ge3$ is odd, the two best indices are $(n-3)/2$ and $(n-1)/2$.
\end{corollary}
\begin{proof}
By (2.6) and (2.7) we may take
\[
        G(t)=\left(\frac{t}{1+t}\right)^{p+1}
        \qquad\hbox{and}\qquad G(t)=t^{p+1},
\]
respectively, in Theorem~B, with $M=n+1$ and $J=p+L$. The terms of index less than $p$ vanish. Dividing by $n!$ and, for the factorial moment, multiplying by $p!$ does not affect the choice of $L$. In both cases $d=p-1$ and $H_d=\binom{p+1}2$. For the probability,
\[
              \frac{G''(t)}2=\frac{(p+1)t^{p-1}(p-2t)}{2(1+t)^{p+3}}.
\]
Since $X=z+z^2+O(z^3)$, we get $H_{d+1}=-(p+1)(2p+1)$ for the probability and $H_{d+1}=(p-1)\binom{p+1}2$ for the factorial moment. Write $n-p=2h+\varepsilon$, where $\varepsilon=0,1$. Then $q=h+1$ and $J_*-p=h+\varepsilon-1$. For $\varepsilon=0$ we therefore stop at $L=h-1$ in (3.8) and, if $p\ge2$, at $L=h$ in (3.9). For $\varepsilon=1$ we stop at $L=h$ in both.

For the mean, the $j$th summand in (3.9) is $2j!(n-1-j)!/n!$. It is the sum of the terms of (3.1) at $i=j+1$ and $i=n-j$, counting the term twice if the indices coincide. For even $n$ we count each term once at $L=n/2-1$. For odd $n$ the two stated choices of $L$ omit the middle term or count it twice. Positivity of the summands rules out any further ties.
\end{proof}

\section{Superasymptotic expansions and optimal truncation}

\subsection{The probability of having a strong fixed point}

For each positive integer $\ell$ put $C_\ell(z)=(1-(1+X)^{-\ell})/z$. Thus $C_1=A$ and
\[
       C_2=2A-zA^2,\qquad c_j:=[z^j]C_2=2a_j-\sum_{i=0}^{j-1}a_i a_{j-1-i}.
\]
By (2.6) the convolution in $c_j$ counts permutations with exactly one strong fixed point. There are at most $b_j$ of these. Thus $2j!-3b_j\le c_j\le2j!$, and (2.13) gives
\[
       2j!-8(j-1)!\le c_j\le 2j!\quad(j\ge1).                       \tag{4.1}
\]
Since $c_0,\ldots,c_4$ are $2,-1,2,4,22$ and (4.1) gives $c_j>0$ for $j\ge5$, only $c_1$ is negative.

On putting $u=0$ in (3.6) we have $(1+X)^{-2}=1-zC_2$, so $\Phi_j(0)=-c_{j-1}$ for $j\ge1$. Since $b_n/n!=1-P_n(0)$, (3.7) gives, for fixed $J\ge1$,
\[
 \frac{b_n}{n!}=\sum_{j=1}^J\frac{c_{j-1}}{(n)_j}+O_J(n^{-J-1})
       =\sum_{m=1}^J\frac{\beta_m}{n^m}+O_J(n^{-J-1}),\qquad
 \beta_m=\sum_{j=0}^{m-1}\stir{m-1}j c_j,                           \tag{4.2}
\]
where the braces denote Stirling numbers of the second kind. Kote\v{s}ovec used the same Stirling transform with the opposite sign in his 2015 program \cite[A256168]{oeis}. To obtain $\beta_m$, collect the coefficients of $n^{-m}$ using
\[
  \frac1{(n)_j}=\frac1{n^j}\prod_{i=1}^{j-1}\frac1{1-i/n}
       =\sum_{m\ge j}\stir{m-1}{j-1}n^{-m}\qquad(1\le j\le n).
\]

Taking $J=6$ gives (1.2). The coefficients $c_j$ themselves admit a similar expansion. Take $G(t)=1-(1+t)^{-2}$, $M=j+1$ and $J=2$ in (3.5). Since $G'(X)=2(1-zC_3)$ and $C_3=3-3z+O(z^2)$, we get
\[
        c_j=2j!-6(j-1)!+6(j-2)!+O((j-3)!).
\]

\subsection{Truncation near the least term}

Put $v=u-1$ and write $M=n+1=2q+\delta$, where $\delta=0,1$. The last integer less than $M/2$ is $J_0=\lfloor n/2\rfloor$. Taking $G(t)=t/(1-vt)$ in Theorem~A, we see from (2.8) and (3.6) that the contribution of compositions having a part greater than $M/2$ is precisely $n!S_{n,J_0}(u)$. Put
\[
 \mathcal E_M(u)=n!\big(P_n(u)-S_{n,J_0}(u)\big),\qquad
 \Psi_s(u)=[z^s]\frac{v}{(1-vX)^3}.
\]
Since $G''(X)/2=v/(1-vX)^3$, we have for each fixed positive integer $L$, as $q\to\infty$,
\[
 \mathcal E_M(u)=\sum_{\substack{i,j\ge0\\i+j<L}} f(q-i)f(q-j)\Psi_{\delta+i+j}(u)
                         +O_L\big(f(q)^2q^{-L}\big).                \tag{4.3}
\]
The order of the error in (4.3) is sharp. Replacing $L$ by $L+1$ adds the $L+1$ pairs with $i+j=L$. For each such pair $q^Lf(q-i)f(q-j)/f(q)^2\to1$. Thus for fixed $\delta$, multiplying the remainder in (4.3) by $q^L/f(q)^2$ gives the limit $(L+1)\Psi_{\delta+L}$ in the coefficient norm. This polynomial is nonzero since $[u^{s+1}]\Psi_s=\binom{s+2}2$.

Taking $L=2$ gives
\[
 \frac{\mathcal E_{2q}}{f(q)^2}=v+\frac{6v^2}{q-1}+O(q^{-2}),\qquad
 \frac{\mathcal E_{2q+1}}{f(q)^2}=3v^2+\frac{6v^2+12v^3}{q-1}+O(q^{-2}).
                                                                    \tag{4.4}
\]
At $u=0$ the error in approximating $b_n/n!$ has the opposite sign to the error in approximating $P_n(0)$. By (4.4) and Stirling's formula,
\[
 \frac{b_n}{n!}-\sum_{j=1}^{J_0}\frac{c_{j-1}}{(n)_j}
   =-\frac{\mathcal E_{n+1}(0)}{n!}
   \sim\begin{cases}
    \phantom{-}2^{-n}\sqrt{2\pi/n},&n\text{ odd},\\[3pt]
    -3\cdot2^{-n}\sqrt{\pi}\,(2/n)^{3/2},&n\text{ even}.
   \end{cases}
\]

\subsection{The least term and the best partial sum}

For $P_n(0)$ take $G(t)=t/(1+t)$ in Theorem~B. Here $d=0$, $H_0=-1$ and $H_1=3$. Thus for all sufficiently large $n$ the best index is $J_*=n-q=\lfloor n/2\rfloor$. We now find the last exception and make the same comparison for the whole distribution.

\begin{theorem}
The following minima are attained uniquely at the indicated indices.
\[
 \begin{array}{lll}
 \displaystyle\min_{0\le j\le n}\frac{\|\Phi_j\|}{(n)_j}
       &j=\lceil n/2\rceil & (n\ge11),\\[6pt]
 \displaystyle\min_{0\le J\le n}\|P_n-S_{n,J}\|
       &J=\lfloor n/2\rfloor & (n\ge8),\\[6pt]
 \displaystyle\min_{0\le J\le n}|P_n(0)-S_{n,J}(0)|
       &J=\lfloor n/2\rfloor & (n\ge9).
 \end{array}
\]
None of the three lower bounds on $n$ can be decreased.
\end{theorem}

\begin{proof}
\emph{The least term.}
We first determine the signs of the coefficients of $\Phi_j$. Put
\[
       D_p=A^p(1-zA)^2,\qquad w_k=[z^k]A^2,\qquad t_k=w_k-2a_k.
\]
By (3.6), $[u^p]\Phi_j=(p+1)[z^{j-p}]D_p$ for $0\le p\le j$. Since $a_1=0$, for $r\ge3$ we have
\[
              0\le t_r=\sum_{i=2}^{r-2}a_i a_{r-i}\le 2(r-3)(r-2)!.
\]
For $r\ge4$ we use $a_i a_{r-i}\le i!(r-i)!$, which is largest at $i=2$ and $i=r-2$ on the indicated range.

We have $D_1=1-2z+2z^2-z^3+O(z^4)$. For $k\ge4$, (2.4) gives
\[
 \begin{aligned}
 {}[z^k]D_1&\ge a_k-2w_{k-1}\ge (k-2)a_{k-1}-w_{k-1}\\
          &=(k-4)a_{k-1}-t_{k-1}\ge(k-4)\big(a_{k-1}-2(k-3)!\big)\ge0,
 \end{aligned}
\]
where $a_{k-1}\ge(k-1)!/2$ by the proof of Proposition~3.3. In $D_2=AD_1$ the coefficients of $z^2$ and $z^3$ are 3 and 0. For $k\ge4$ the coefficient of $z^k$ is at least $a_k-2a_{k-1}-a_{k-3}\ge0$, since (2.3) gives $a_k\ge(k-1)a_{k-1}$ and $a_{k-1}\ge a_{k-3}$. Multiplying by $A$ preserves the constant and linear coefficients $1,-2$. Each coefficient of degree $k\ge2$ is then at least $a_k-2a_{k-1}\ge0$. Thus for $p\ge2$ the only negative coefficient of $D_p$ is that of $z$.

The negative cubic term of $D_1$ contributes only to $\Phi_4$. For $j\ge5$ the only negative coefficients of $\Phi_j$ are the constant term $-c_{j-1}$ and the coefficient $-2j$ of $u^{j-1}$. Since $\Phi_j(1)=0$, the positive coefficients sum to $c_{j-1}+2j$. Hence
\[
                         \|\Phi_j\|=2(c_{j-1}+2j).                  \tag{4.5}
\]
We claim that
\[
                j<\frac{\|\Phi_{j+1}\|}{\|\Phi_j\|}<j+1
                            \qquad(j\ge6).                         \tag{4.6}
\]
Put $k=j-1$. By (2.4) and $c_k=2a_k-w_{k-1}$,
\[
              B_k:=c_{k+1}-(k+1)c_k
                 =6a_{k-1}+t_k+(k+1)t_{k-1}-2w_{k-2}.
\]
By (2.4), $a_{k-1}-w_{k-2}\ge(k-3)a_{k-2}$. Using $t_k,t_{k-1}\ge0$ and $a_i\ge i!/2$ for $i\ge2$, we obtain
\[
 B_k\ge4a_{k-1}+2(k-3)a_{k-2}\ge(3k-5)(k-2)!>2(j^2-j-1).
\]
The last inequality holds at $k=5$. Thereafter the left side increases by a factor of at least four while the right side less than doubles. Using $w_{k-2}\ge2a_{k-2}$ and the upper bound on $t_r$, we get
\[
 \begin{aligned}
 c_k-B_k&=2(k-4)a_{k-1}+4w_{k-2}-t_k-kt_{k-1}\\
        &\ge (k-3)!\big((k-5)^3+4(k-5)^2+(k-5)+2\big)>0.
 \end{aligned}
\]
By (4.5), subtracting $j\|\Phi_j\|/2$ from $\|\Phi_{j+1}\|/2$ gives $B_k-2(j^2-j-1)>0$. Subtracting $(j+1)\|\Phi_j\|/2$ instead gives $B_k-c_k-2(j^2-1)<0$. This proves (4.6).

The ratio of successive term norms is $\|\Phi_{j+1}\|/((n-j)\|\Phi_j\|)$. For $0\le j\le5$ it is less than one when $n\ge11$, since the first seven norms $\|\Phi_j\|$ are $1,4,8,16,28,64,274$. For $6\le j<n$, (4.6) puts the ratio strictly between $j/(n-j)$ and $(j+1)/(n-j)$. Thus the terms decrease in norm for $2j+1\le n$ and increase for $2j\ge n$, giving the unique minimum at $\lceil n/2\rceil$.

\emph{The best partial sums.}
Suppose $n\ge65$. Put $h=q-1$, $N=h-1$ and $\Delta_J=n!(P_n-S_{n,J})/(h!)^2$. We shall prove that
\[
             \|\Delta_{J_0}\|<\min\left\{14,\left(2-\frac8N\right)q^\delta\right\}.
                                                                    \tag{4.7}
\]
By Theorem~A, $(h!)^2\Delta_{J_0}$ is the total weight of the marked permutations in which every gap has length at most $h$. Each mark has weight $v=u-1$. If $n$ is odd and the middle position $q$ is marked, the two halves contribute $m_h(u)^2$ and the middle mark contributes $v$. Otherwise take the last mark to the left of the middle and the first to the right. For even $n$ the middle lies between $q$ and $q+1$. Both marks must exist, since a missing mark on either side would leave a gap of length at least $q$.

Let $i<j$ be the positions of these consecutive marks. Put $a=i-1$, $b=n-j$ and $c=j-i-1$. The $c$ intervening entries may occur in any order but none is marked. Outside the two marks we may mark any subset of the strong fixed points, giving the factors $m_a(u)$ and $m_b(u)$. Consequently
\[
     \Delta_{J_0}=vU(u)+v^2 V(u),\qquad
     U(u)=\begin{cases}P_h(u)^2,&n\text{ odd},\\0,&n\text{ even},\end{cases}
     \qquad V(u)=\sum_{a,b,c}\frac{m_a(u)m_b(u)c!}{(h!)^2}.          \tag{4.7a}
\]
The sum is over $0\le a,b,c\le h$ with $a+b+c=n-2$. For odd $n$ we also require $a,b<h$, since neither of the two marks is at $q$.

At $u=1$ each summand of $V$ is $a!b!c!/(h!)^2$. For an upper bound, group the triples by $r=\min(a,b,c)$, counting a tie once for each choice of a smallest part. Put $K=\lfloor2h/3\rfloor$. Then $r\le K$ and
\[
       \sum_{r=1}^K\frac{r+1}{\binom Nr}
        \le\frac2N+\frac3{\binom N2}+\frac4{\binom N3}
                         +\frac{N^2}{2\binom N4}<\frac3N.
\]
Indeed, $K\le N-4$, so $\binom Nr\ge\binom N4$ for $4\le r\le K$, and $\sum_{r=4}^K(r+1)\le N^2/2$. After multiplication by $N$ the middle expression decreases for $N\ge31$ and is less than 3 at 31.

For fixed sum the product of two factorials is largest at an endpoint of the allowed interval. For even $n$, once we fix a smallest part $r$, the other two sum to $2h-r$ and lie between $h-r$ and $h$. Thus there are at most $r+1$ choices, each contributing at most $r!h!(h-r)!/(h!)^2=1/\binom hr$. For odd $n$, if $a$ or $b$ is smallest the other two sum to $2h-1-r$ and are bounded above by $h-1$ and $h$. There are at most $r+1$ choices, each contributing at most $1/(h\binom Nr)$. If $c$ is smallest, both other parts are at most $h-1$, so $r\ge1$ and there are at most $r$ choices, each contributing at most $1/(h\binom hr)$. Separating the terms with $r=0$ and using $\binom hr\ge\binom Nr$ gives
\[
 V(1)\le 3(1+3/N)\quad(n\ \text{even}),\qquad
 V(1)\le (2+9/N)/h\quad(n\ \text{odd}).
\]
For even $n$, $\|\Delta_{J_0}\|\le4V(1)<14<(2-8/N)q$, proving (4.7).

For odd $n$ we use the cancellation in the first two coefficients. Write $U_i=[u^i]U(u)$, $V_i=[u^i]V(u)$, $x=a_h/h!$ and $y=a_{h-1}/(h-1)!$. By (2.13), $x,y>10/11$. Thus $U_0=x^2>U_1+2V_0$, since $U_1\le1-x^2$ and $V_0\le V(1)<3/h$. Also
\[
                         V_0\ge 2y/h,\qquad U_1\ge4xy/h.
\]
The triples $(0,h-1,h)$ and $(h-1,0,h)$ contribute $y/h$ apiece to $V_0$. A permutation of $[h]$ may have its only strong fixed point at either end, so $[u]P_h\ge2a_{h-1}/h!=2y/h$. Hence $U_1=2x[u]P_h\ge4xy/h$.

Now $v(U_0+U_1u)+v^2V_0$ vanishes at 1 and its only negative coefficient is $V_0-U_0$, since $U_0>U_1+2V_0$. Its norm is therefore $2(U_0-V_0)$. Since $U(1)=1$, the remaining terms in (4.7a) have norm at most $2(1-U_0-U_1)+4(V(1)-V_0)$. Thus
\[
 \|\Delta_{J_0}\|\le 2+4V(1)-2U_1-6V_0
 \le 2+\frac{8+36/N-(8x+12)y}h < 2-\frac8N,
\]
since $(8x+12)y>2120/121>16+44/31$. This proves (4.7).

We can compare the errors for the whole distribution by considering only the constant terms. If $H(1)=0$, then $\|H\|\ge2|H(0)|$, since the nonconstant coefficients sum to $-H(0)$. We shall show that
\[
            |\Delta_J(0)-\Delta_{J_0}(0)|>\|\Delta_{J_0}\|
                     \qquad(J\ne J_0).                              \tag{4.8}
\]
Indeed, $\Delta_J(1)=0$ for every $J$. Thus (4.8) and the triangle inequality give $|\Delta_J(0)|>\tfrac12\|\Delta_{J_0}\|\ge|\Delta_{J_0}(0)|$ and hence $\|\Delta_J\|\ge2|\Delta_J(0)|>\|\Delta_{J_0}\|$.

We have $\Phi_j(0)=-c_{j-1}$ for $j\ge1$, so
\[
       f(q)^2\big(\Delta_j(0)-\Delta_{j-1}(0)\big)=(n-j)!\,c_{j-1}.
\]
For $j\ge3$ these differences are positive. Thus for $J\ge2$ and $J\ne J_0$ the absolute difference in (4.8) is at least the increment at $j=J_0$ if $J<J_0$, and at $j=J_0+1$ if $J>J_0$. At either index $j-1\ge q-2$ and $(n-j)!(j-1)!\ge q^\delta f(q)^2$. Consequently, by (4.1) and (4.7),
\[
 |\Delta_J(0)-\Delta_{J_0}(0)|\ge \left(2-\frac8{q-2}\right)q^\delta>\|\Delta_{J_0}\| .
\]
For $J=0,1$ use $c_0=2$, $c_1=-1$ and
\[
 \sum_{j=3}^{J_0}(n-j)!\,c_{j-1}\le2(n-3)!+6n(n-4)!<9(n-3)!.
\]
The term for $j=3$ is $2(n-3)!$. Each subsequent term is at most $2(n-j)!(j-1)!\le12(n-4)!$ by (4.1). For $J=1$ the negative increment at $j=2$ therefore exceeds the sum of the later increments in absolute value. For $J=0$ we also include $2(n-1)!$ before division by $(h!)^2$. In either case the left side of (4.8) is at least $((n-2)!-9(n-3)!)/(h!)^2>14$, since $(n-2)!/(h!)^2\ge\binom{2h-1}h/h\ge\binom{2h-1}2/h$ and $h\ge32$.

\emph{The remaining values of $n$.}
Start with $m_0=\Phi_0=1$. With primes denoting differentiation with respect to $u$, compute for $1\le n\le64$
\[
         \Phi_n=(v^2m_{n-1})',\qquad m_n+vm_n'=n m_{n-1}+\Phi_n.     \tag{4.9}
\]
Differentiating $v^2zF/(1-vzF)$ with respect to $u$ gives $(1-vzF)^{-2}-1$. By (2.8) and (3.6) the coefficients of $z^n$ on the two sides are $(v^2m_{n-1})'$ and $\Phi_n$. In particular $[v^s]\Phi_n=(s+1)(n-1)!\mu_{n-1,s-1}$ for $s\ge1$. Thus the coefficient of $v^s$ in the second identity gives (3.2) with $p=s$, multiplied by $(s+1)n!$. The constant terms in $v$ agree. To compute $m_n$, observe that $[u^i](m_n+vm_n')=(i+1)([u^i]m_n-[u^{i+1}]m_n)$. Starting with $[u^{n+1}]m_n=0$, we solve for $[u^i]m_n$ in decreasing order of $i$. Each division by $i+1$ is exact since $m_n$ has integer coefficients.

For each $n$ start with $R=m_n$. Successively subtract $(n-j)!\Phi_j$ from $R$ for $j=0,\ldots,n$, recording after each subtraction
\[
                 (n-j)!\|\Phi_j\|,\qquad \|R\|,\qquad |R(0)|.
\]
At index $j$ we have $R=n!(P_n-S_{n,j})$, so these are the three quantities in the statement multiplied by $n!$. For each of the three minima we compare the value at the proposed index with the values at all other indices, using exact integer arithmetic. The largest $n\le64$ for which the proposed index fails to give a strict minimum is 10 for the term norm, 7 for the error in norm and 8 for the error at zero. This proves all three assertions, including sharpness.
\end{proof}

\section{Exponential generating functions and exponential integrals}

For a formal series $V(z)=\sum_{n\ge0}v_nz^n$ put $\widehat V(z)=\sum_{n\ge0}v_nz^n/n!$. In particular
\[
 K(z):=\widehat F(z)=\frac1{1-z},\qquad
 \widehat A(z)=\sum_{n\ge0}\Pn(I_n=0)z^n,\qquad
 \widehat B(z)=\sum_{n\ge0}\Pn(I_n>0)z^n.
\]
The strong fixed point separating two gaps contributes a factor of $z$. If $T$ is a second formal series, passing to exponential generating functions turns the product $zVT$ into a convolution, since
\[
 \widehat{zVT}(z)=(\widehat V*\widehat T)(z)
            :=\int_0^z\widehat V(t)\widehat T(z-t)\,dt ,
 \qquad
 \int_0^z\frac{t^i}{i!}\frac{(z-t)^j}{j!}\,dt=\frac{z^{i+j+1}}{(i+j+1)!}.
\]
For $z>0$ the last integral is the volume of the region $0<t_1<\cdots<t_{i+j+1}<z$. Fixing $t_{i+1}=t$ leaves volumes $t^i/i!$ below $t$ and $(z-t)^j/j!$ above it. The convolution identity follows coefficientwise and holds in any common disk of convergence, integrating along the segment from 0 to $z$.

Write $g^{*1}=g$ and $g^{*(p+1)}=g^{*p}*g$. If we prescribe all $p$ strong fixed points, each gap contributes $\widehat A$. If we mark $p$ strong fixed points, each gap contributes $K$. Thus (2.6) and (2.7) give
\[
 \sum_{n\ge0}\Pn(I_n=p)z^n=\widehat A^{*(p+1)}(z),\qquad
 \mathcal J_p(z)=K^{*(p+1)}(z).
\]
Summing the probabilities with weights $u^p$ and the binomial moments with weights $(u-1)^p$ gives
\[
 \mathcal M(z,u):=\sum_{n\ge0}P_n(u)z^n
       =\sum_{p\ge0}u^p\widehat A^{*(p+1)}(z)
       =\sum_{p\ge0}(u-1)^p K^{*(p+1)}(z).
\]
For $|z|\le r<1$ both $K$ and $\widehat A$ are bounded by $1/(1-r)$ in absolute value. Successive integrations bound either convolution power by $|z|^p/(p!(1-r)^{p+1})$. Both series therefore converge locally uniformly for $|z|<1$ and all $u$. Applying the convolution rule to $B=zAF$ gives
\[
       \widehat A+K*\widehat A=K,\qquad
       \widehat B=K*\widehat A=K-\widehat A.                         \tag{5.1}
\]

\subsection{Continuation across the circle of convergence}

Keep $X=zF$ and let $G$ satisfy the coefficient bound in Theorem~A. Put
\[
 \mathcal H_G(z)=\sum_{n\ge0}\big([w^{n+1}]G(X(w))\big)\frac{z^n}{n!}
                =\sum_{m\ge1}\gamma_m K^{*m}(z).
\]
Indeed, $X^m/z=z^{m-1}F^m$ gives $K^{*m}$ by the convolution rule. By (2.8), $\mathcal M=\mathcal H_G$ for $G(t)=t/(1+(1-u)t)$. For polynomial coefficients we take sums and integrals in the coefficient $\ell^1$ norm of Section~1, allowing absolutely summable sequences of coefficients.

\begin{theorem}
The function $\mathcal H_G$ continues analytically to $\C\setminus[1,\infty)$. In a slit neighborhood of 1,
\[
        \mathcal H_G(z)=\frac{\gamma_1}{1-z}
            -\mathcal H_{G'}(z-1)\log(1-z)+H_G(z),                  \tag{5.2}
\]
where $H_G$ is holomorphic at 1 and $\log(1-z)$ is real for real $z<1$.
\end{theorem}

The derivative in (5.2) also occurs in Sauzin's chain rule \cite[Chapter~6, see Theorem~30.9 and (186) in the preprint]{sauzin}. We give a direct proof.

\begin{proof}
For $m\ge2$ we have
\[
 K^{*m}(z)=z^{m-1}\int_{\Delta_{m-1}}\prod_{j=1}^m
                    \frac1{1-zt_j}\,dt_1\cdots dt_{m-1},
\]
where $\Delta_{m-1}$ is given by $t_j\geq0$, $t_1+\cdots+t_{m-1}\leq1$ and $t_m=1-\sum_{j<m}t_j$. On a compact subset of the slit plane each $|1-zt_j|^{-1}$ is bounded by a constant $C_0$. Since the simplex has volume $1/(m-1)!$, we get $|K^{*m}(z)|\le |z|^{m-1}C_0^m/(m-1)!$. The bound on $\gamma_m$ now gives local uniform convergence.

Near 1 the portion of each simplex on which every $t_j\leq2/3$ gives a holomorphic contribution, by the same estimate. The remaining $m$ corners are disjoint and congruent. In the corner $t_m>2/3$, put $w=z(1-t_m)$ and $t_j=(1-t_m)u_j$ for $1\leq j<m$. The $u_j$ sum to one. The Jacobian on the slice is $(1-t_m)^{m-2}$, and $z\,dt_m=-dw$. Thus this corner contributes
\[
                    \int_0^{z/3}\frac{K^{*(m-1)}(w)}{1-z+w}\,dw.
\]
Each of the $m$ corners contributes the same integral. Since the constant term $\gamma_1$ of $G'$ does not enter $\mathcal H_{G'}$, summing over $m\ge2$ with weights $m\gamma_m$ gives
\[
                  \int_0^{z/3}\frac{\mathcal H_{G'}(w)}{1-z+w}\,dw.
\]
Subtract $\mathcal H_{G'}(z-1)$ from the numerator and add it back. The quotient of the difference by $w-(z-1)$ is holomorphic even at $w=z-1$. The constant we added back is multiplied by $\log(1-2z/3)-\log(1-z)$. Only the second logarithm is singular at 1. Restoring the term $\gamma_1 K(z)$ gives (5.2).
\end{proof}

Choosing a corner of the simplex gives the same factor $m$ as choosing one large part in Section~3.2. Applying (5.2) to $G'$ gives $G''(0)$ as the coefficient of $1/(1-z)$ and $\mathcal H_{G''}(z-1)$ as the coefficient of $-\log(1-z)$. These determine the coefficients for two large parts in Theorem~A, since
\[
  [z^s]\frac{G''(X)}2=
  \begin{cases}
     G''(0)/2,&s=0,\\[2pt]
     \dfrac{(s-1)!}{2}[z^{s-1}]\mathcal H_{G''}(z),&s\ge1 .
  \end{cases}
\]
The factor $1/2$ accounts for choosing the two positions without regard to order.

We record the coefficient calculation with the singularity at $\rho>0$. Suppose $V$ is analytic in a disk of radius greater than $\rho$ cut along $[\rho,\infty)$ and near $\rho$ has the form
\[
        V(z)=\frac{c}{\rho-z}-\chi(z-\rho)\log(\rho-z)+H_0(z),
\]
where $\chi$ and $H_0$ are holomorphic at 0 and $\rho$, respectively, and $\log(\rho-z)$ is real for real $z<\rho$. Subtract the pole and deform Cauchy's circle to $|z|=\rho+\eps$ and the two sides of the cut, with $\eps>0$ sufficiently small. For fixed $n$ a circle of radius $r$ about $\rho$ contributes $O(r(1+|\log r|))$. At $\rho+t$ the upper and lower values of $\log(\rho-z)$ are $\log t-i\pi$ and $\log t+i\pi$. The jump in $V$ from below to above is therefore $2\pi i\chi(t)$. Thus
\[
 [z^n]V=\frac{c}{\rho^{n+1}}+
       \int_0^\eps\frac{\chi(t)}{(\rho+t)^{n+1}}\,dt+O((\rho+\eps)^{-n}).
\]
The substitution $y=t/(\rho+t)$ gives, for $0\le j<n$,
\[
 \int_0^\infty\frac{t^j}{(\rho+t)^{n+1}}\,dt
       =\frac{j!(n-j-1)!}{n!\rho^{n-j}}.
\]
For fixed $j$ the integral from $\eps$ to infinity is exponentially small relative to $\rho^{-n}$. Expand $\chi(t)$ through degree $J-1$ and use the same integral with $j=J$ to bound the remainder. For fixed $J\ge1$ this gives
\[
 [z^n]V=\frac{c}{\rho^{n+1}}
    +\sum_{j=0}^{J-1}\frac{\chi^{(j)}(0)(n-j-1)!}{n!\rho^{n-j}}
    +O_{V,J}(\rho^{-n}n^{-J-1}).                                    \tag{5.3}
\]
In (5.2) we have $\rho=1$ and $\chi^{(j)}(0)=\mathcal H_{G'}^{(j)}(0)=[z^{j+1}]G'(X)$. Thus (5.3) recovers the fixed-order expansion in the proof of Theorem~3.2. In particular, for $G(t)=t/(1+(1-u)t)$ we have $\chi^{(j)}(0)=\Phi_{j+1}(u)$, giving (3.7).

\subsection{The coefficients in the inverse power expansion}

The exponential generating function for the Stirling numbers in (4.2) gives
\[
       \sum_{m\ge1}\beta_m\frac{z^{m-1}}{(m-1)!}
                     =\widehat C_2(e^z-1).                          \tag{5.4}
\]
Kote\v{s}ovec recorded the leading estimate in \cite[A256168]{oeis} for the coefficients $-\beta_m$ of $a_n/n!$. In (5.4) the pole gives the leading term for $\beta_m$ and the logarithm gives the successive corrections.

\begin{theorem}
Put $\rho=\log 2$ and $h_j=j![z^j]\,2\widehat C_3(2(e^z-1))$. For every fixed $L\geq1$, as $m\to\infty$,
\[
 \beta_m=\frac{(m-1)!}{\rho^m}
   -\sum_{j=0}^{L-1}h_j\frac{(m-2-j)!}{\rho^{m-1-j}}
   +O_L\left(\frac{(m-2-L)!}{\rho^{m-1-L}}\right).
\]
\end{theorem}
\begin{proof}

Taking $G(t)=1-(1+t)^{-\ell}$ in (5.2) gives
\[
 \widehat C_\ell(z)=\frac{\ell}{1-z}
         +\ell\widehat C_{\ell+1}(z-1)\log(1-z)+H_\ell(z),
\]
where $H_\ell$ is holomorphic at 1. Indeed, $G'(X)=\ell(1-zC_{\ell+1})$ gives $\mathcal H_{G'}=-\ell\widehat C_{\ell+1}$. In particular $\widehat B=K-\widehat A$ has logarithmic part $-\widehat C_2(z-1)\log(1-z)$. For $|z|<1$ the preimage of $[1,\infty)$ under $z\mapsto e^z-1$ is $[\rho,1)$. Thus, up to a function holomorphic at $\rho$, the right side of (5.4) is
\[
       \frac1{\rho-z}
       +2\widehat C_3\big(2(e^{z-\rho}-1)\big)\log(\rho-z).
\]
Indeed, $(2-e^z)/(\rho-z)$ is holomorphic at $\rho$ with value 2, so $2/(2-e^z)-1/(\rho-z)$ and $\log(2-e^z)-\log(\rho-z)$ are both holomorphic there. Thus $\chi(t)=-2\widehat C_3(2(e^t-1))$ in (5.3) and $\chi^{(j)}(0)=-h_j$. Take $n=m-1$ and $J=L$ and multiply by $(m-1)!$.
\end{proof}

\subsection{Laplace inversion and the exponential integrals}

For real $u$ the measure with moments $m_n(u)$ is known from the theory of co-recursive Laguerre polynomials. We derive it from the gap preceding the first mark. Differentiating the resulting integral at $u=1$ gives the factorial moments of $I_n$ (Corollary~5.4).

Put $\lambda=1-u$. By Theorem~5.1 the series $\sum_{p\ge0}(-\lambda)^p K^{*(p+1)}(z)$ continues $\mathcal M$ to $\C\setminus[1,\infty)$ locally uniformly in $u$. With no marks we have a single unrestricted gap, contributing $K$. Otherwise the gap preceding the first mark contributes $K$, the mark has weight $u-1=-\lambda$, and the remaining permutation contributes $\mathcal M$. Hence
\[
                  \mathcal M=K-\lambda K*\mathcal M.
\]
For $t\ge0$ the bound $|K(-t)|\le1$ gives $|K^{*(p+1)}(-t)|\le t^p/p!$ and $|\mathcal M(-t,u)|\le e^{|\lambda|t}$. For $s>0$ put
\[
 W(s)=\int_0^\infty\frac{e^{-st}}{1+t}\,dt
     =e^s\int_s^\infty\frac{e^{-\xi}}{\xi}\,d\xi=e^sE_1(s).
\]
Substituting $-y$ for the variable of integration in the convolution gives
\[
 (K*\mathcal M)(-t,u)=-\int_0^t K(-y)\mathcal M(y-t,u)\,dy.
\]
For $s>|\lambda|$ the Laplace transforms of $K(-t)$ and $\mathcal M(-t,u)$ converge absolutely and $|\lambda|W(s)<1$. Transforming the convolution equation and solving for the transform of $\mathcal M(-t,u)$ gives
\[
   \int_0^\infty e^{-st}\mathcal M(-t,u)\,dt
       =\frac{W(s)}{1-\lambda W(s)}
       =\frac{e^sE_1(s)}{1-\lambda e^sE_1(s)}.                    \tag{5.5}
\]

The change of variable $\xi=s+x$ in the integral for $E_1(s)$ gives
\[
             W(s)=\int_0^\infty\frac{e^{-x}}{s+x}\,dx .
\]
This formula continues $W$ to $\C\setminus(-\infty,0]$. It also explains the occurrence of the other exponential integral. For $x>0$ write $\operatorname{Ei}(x)=\operatorname{PV}\int_{-\infty}^x(e^\xi/\xi)\,d\xi$, where $\operatorname{PV}$ denotes the Cauchy principal value. The substitution $\xi=x-y$ gives
\[
 \operatorname{PV}\int_0^\infty\frac{e^{-y}}{y-x}\,dy
       =-e^{-x}\operatorname{PV}\int_{-\infty}^x\frac{e^\xi}{\xi}\,d\xi
       =-e^{-x}\operatorname{Ei}(x).
\]
As $s$ approaches $-x$ from above or below, the semicircular indentation about $y=x$ contributes $\mp i\pi e^{-x}$, respectively. Thus, putting $Q(x)=e^{-x}\operatorname{Ei}(x)$ and $Y(x)=\pi e^{-x}$, we have
\[
                     W(-x\pm i0)=-Q(x)\mp iY(x).
\]
See also \cite[(6.5.1)]{temme}.

The pivots of Kim and Stanton \cite[Lemma~3.2]{ks} are precisely the strong fixed points. Taking $X=Y=1$ and $Z=u$ in their notation, we find that $m_n(u)$ is the $n$th moment for the monic orthogonal polynomials
\[
  L_0(x)=1,\qquad L_1(x)=x-u,\qquad
  L_{j+1}(x)=(x-2j-1)L_j(x)-j^2L_{j-1}(x)\quad(j\ge1).
\]
The only change in the monic Laguerre recurrence is the replacement of $x-1$ by $x-u$ in $L_1$. In the notation of Letessier \cite[preprint, pp.~6 and 9, (33) and (55)]{letessier}, put $c=\alpha=0$ and $\mu=\lambda$. For Tricomi's function $\Psi$ we have $\Psi(0,0;s)=1$ and $\Psi(1,1;s)=\int_0^\infty e^{-st}/(1+t)\,dt=W(s)$. Thus his Stieltjes transform gives the quotient in (5.5), and for $\lambda\le0$ his density gives the weight in (5.6). For $\lambda>0$ the weight and the negative eigenvalue occur in Krueger and Soffer \cite[Theorem~1]{krs}. We use the sign convention for $\operatorname{Ei}$ in (46) and (49) of their preprint.

\begin{theorem}
Let $u$ be real and put $\lambda=1-u$. For $\operatorname{Re}z<1$,
\[
 \mathcal M(z,u)=D_\lambda(z)+\int_0^\infty
             \frac{e^{-(1-z)x}}{(1+\lambda Q(x))^2+\lambda^2Y(x)^2}\,dx,        \tag{5.6}
\]
where $D_\lambda(z)=0$ for $\lambda\le0$. For $\lambda>0$ let $\alpha$ be the unique positive solution of $\lambda e^\alpha E_1(\alpha)=1$. Then $0<\alpha<\lambda$ and
\[
                      D_\lambda(z)=\frac{\alpha}{\lambda(\lambda-\alpha)}e^{-\alpha z}.
\]
\end{theorem}
\begin{proof}
Put $R_\lambda=W/(1-\lambda W)$. For $s$ off the real axis,
\[
 \operatorname{Im}W(s)=-(\operatorname{Im}s)
                      \int_0^\infty\frac{e^{-x}}{|s+x|^2}\,dx.
\]
Thus any pole of $R_\lambda$ off the cut must be on the positive real axis. There $W$ decreases strictly from infinity to zero. Hence there is just one pole $\alpha$ if $\lambda>0$ and none otherwise. For $\lambda>0$ the defining integral gives $1/\lambda=W(\alpha)<1/\alpha$, so $0<\alpha<\lambda$. Differentiating $e^sE_1(s)$ gives $W'(s)=W(s)-1/s$. Thus the residue at $\alpha$ is
\[
                     -\frac1{\lambda^2W'(\alpha)}=\frac{\alpha}{\lambda(\lambda-\alpha)}.
\]

For $x>0$ write $W_\pm=W(-x\pm i0)$ and $R_\pm=R_\lambda(-x\pm i0)$. Subtracting the two fractions and using $W_\pm=-Q(x)\mp iY(x)$, we obtain
\[
 w_\lambda(x):=\frac{R_--R_+}{2\pi i}
    =\frac{W_--W_+}{2\pi i(1-\lambda W_-)(1-\lambda W_+)}
    =\frac{e^{-x}}{(1+\lambda Q(x))^2+\lambda^2Y(x)^2}.
\]
The denominator is positive since $\lambda$ is real and $Y(x)>0$.

If $\lambda>0$, subtract $\alpha/(\lambda(\lambda-\alpha)(s-\alpha))$ from $R_\lambda(s)$. This does not change the difference of the boundary values. Apply Cauchy's integral formula to the resulting function, or to $R_\lambda$ itself if $\lambda\le0$, at a fixed $s>|\lambda|$ in the annulus $\epsilon<|\zeta|<T$ slit along the negative real axis. By \cite[(6.6.2) and (6.12.1)]{temme},
\[
 W(\zeta)=-\log\zeta+O(1)\quad(\zeta\to0),\qquad
 W(\zeta)=1/\zeta+O(|\zeta|^{-2})\quad(|\zeta|\to\infty)
\]
uniformly up to either side of the cut. Thus the two circles contribute $O_{\lambda,s}(\epsilon(1+|\log\epsilon|))$ and $O_{\lambda,s}(T^{-1})$. We go from $-T$ to $-\epsilon$ above the cut and in the opposite direction below it. On letting $\epsilon\to0$ and $T\to\infty$ we get
\[
 R_\lambda(s)=\frac{\alpha}{\lambda(\lambda-\alpha)(s-\alpha)}+\int_0^\infty\frac{w_\lambda(x)}{s+x}\,dx,
\]
where the first term is omitted if $\lambda\le0$.

Now $1/(s-\alpha)$ and $1/(s+x)$ are the Laplace transforms of $e^{\alpha t}$ and $e^{-xt}$, respectively. Since $w_\lambda$ is bounded near zero and is $O_\lambda(e^{-x})$ at infinity, the double integral of $e^{-(s+x)t}w_\lambda(x)$ over $t,x>0$ converges absolutely. By (5.5) and uniqueness of the Laplace transform,
\[
       \mathcal M(-t,u)=D_\lambda(-t)+\int_0^\infty e^{-tx}w_\lambda(x)\,dx
                         \qquad(t\ge0).
\]
Here both sides are continuous and of exponential order by the estimate preceding (5.5) and the bound on $w_\lambda$. For $\operatorname{Re}z\le r<1$ we have $|e^{zx}w_\lambda(x)|=O_\lambda(e^{-(1-r)x})$ at infinity. Thus both sides of (5.6) are holomorphic in $\operatorname{Re}z<1$ and the result follows by the identity theorem.
\end{proof}

Taking the Laplace transform of (5.6) at $z=-t$ now shows that (5.5) holds for $s>\alpha$ when $\lambda>0$ and for every $s>0$ when $\lambda\le0$. To recover the generating functions for $a_n$ and $b_n$, put $u=0$ and let $\alpha$ be the positive solution of $W(\alpha)=1$. By (5.1) and (5.6), for $\operatorname{Re}z<1$,
\begin{align*}
 \widehat A(z)&=\frac{\alpha}{1-\alpha}e^{-\alpha z}+\int_0^\infty e^{zx}w_1(x)\,dx,\\
 \widehat B(z)&=-\frac{\alpha}{1-\alpha}e^{-\alpha z}+\int_0^\infty e^{zx}\big(e^{-x}-w_1(x)\big)\,dx .
\end{align*}
The pole contributions cancel on addition, as $\widehat A+\widehat B=K$. Taking the $n$th derivative of $\widehat A$ at zero gives the formula of Martin and Kearney \cite[entry A052186]{mk},
\[
             a_n=\frac{\alpha}{1-\alpha}(-\alpha)^n+\int_0^\infty x^n w_1(x)\,dx.
\]
The factor $(-\alpha)^n$ is missing in Barry \cite[Example~14]{barry}.

\begin{samepage}
\begin{corollary}
For $x>0$ and $p=0,1,\ldots$ put $\mathcal V_p(x)=\operatorname{Im}\big[(Q(x)+iY(x))^{p+1}\big]/Y(x)$. Then for $\operatorname{Re}z<1$ and $n\ge0$,
\begin{align}
        \mathcal J_p(z)&=\int_0^\infty e^{-(1-z)x} \mathcal V_p(x)\,dx,              \tag{5.7}\\
        \En[(I_n)_p]&=\frac{p!}{n!}\int_0^\infty x^ne^{-x}\mathcal V_p(x)\,dx .
                                                                         \tag{5.8}
\end{align}
\end{corollary}
\end{samepage}

\begin{proof}
We differentiate (5.6) from the right at $u=1$ so that the discrete mass is absent. Put $v=u-1\ge0$. Then $D_{-v}=0$ in (5.6), and with $\zeta=Q(x)+iY(x)$ the denominator of the integrand is
\[
                  (1-v\zeta)(1-v\overline\zeta).
\]
By the estimates for $W$ above, $Q(x)=\log x+O(1)$ at zero and $Q(x)\sim1/x$ at infinity. In particular $Q$ is bounded above. Hence $1-vQ(x)\ge1/2$ for every $x>0$ and all sufficiently small $v\ge0$. Each differentiation introduces a factor $\zeta$ or $\overline\zeta$ and one more reciprocal factor of modulus at most 2. Thus the $p$th derivative of the reciprocal of the product is $O_p((1+|\log x|)^p)$, uniformly in $v$. With the factor $e^{-(1-z)x}$ this is integrable for $\operatorname{Re}z<1$.

We may therefore differentiate under the integral sign. At $v=0$ the $p$th derivative of the reciprocal, divided by $p!$, is
\[
 \sum_{k=0}^p\zeta^k\overline\zeta^{\,p-k}
   =\frac{\zeta^{p+1}-\overline\zeta^{\,p+1}}{\zeta-\overline\zeta}
   =\mathcal V_p(x).
\]
Since $\mathcal M$ is entire in $u$, the corresponding derivative on the left, divided by $p!$, is $[v^p]\mathcal M(z,1+v)=K^{*(p+1)}(z)$. This continues $\mathcal J_p$ to $\operatorname{Re}z<1$ and proves (5.7). Taking the coefficient of $z^n$ and multiplying by $p!$ gives (5.8).
\end{proof}

We now return to the Poisson point process of the introduction. The factor $x^ne^{-x}/n!$ in (5.8) is the density of the $(n+1)$st arrival time $T$. Recall that $R(t)=\max\{0,Q(t)\}$ and that $Z_n^*$ counts the points in $(-\xi R(T),\eta R(T))$.

\begin{theorem}
Put $P_n^*(u)=\mathbb E u^{Z_n^*}$. As $n\to\infty$,
\[
 \left\|P_n(u)-P_n^*(u)+\frac{\pi^2}{3^{n+1}}
       \left((u-1)^2+\frac{12}{n}(u-1)^3\right)\right\|
                 =O\left(\frac{3^{-n}}{n^2}\right).                \tag{5.9}
\]
Consequently the total variation distance between the distributions of $I_n$ and $Z_n^*$ is
\[
       \frac12\|P_n-P_n^*\|=\frac{2\pi^2}{3^{n+1}}
                        \left(1-\frac{18}{n}+O(n^{-2})\right).
\]
For fixed nonnegative integers $s$ and $L$,
\[
 \frac{\mathbb P(Z_n^*=s)}{s+1}
       =\sum_{j=0}^L\frac{[z^j]A^s(1-zA)^2}{(n)_{s+j}}+O_{s,L}(n^{-s-L-1}). \tag{5.10}
\]
\end{theorem}

\begin{proof}
Put $v=u-1$. Given $T=t$, each count has generating function $1/(1-vR(t))$. By independence,
\[
      P_n^*(u)=\mathbb E\frac1{(1-vR(T))^2},\qquad
      \frac{\mathbb P(Z_n^*=s)}{s+1}=\mathbb E\frac{R(T)^s}{(1+R(T))^{s+2}},
\]
where $0^0=1$. On the other hand, (5.8) and the binomial theorem give
\[
      P_n(u)=\sum_{p=0}^n v^p\En\binom{I_n}p
             =\mathbb E\sum_{p=0}^n v^p\mathcal V_p(T).
\]
Write $\zeta(t)=Q(t)+iY(t)$. Since $Q(t)=\log t+O(1)$ at zero and $Q(t)\sim1/t$ at infinity, $M=\sup_{t>0}t|\zeta(t)|$ is finite. Fix $a>1$ so large that $Q(t)>0$ and $2|\zeta(t)|\le1/2$ for $t\ge a$. We extend the finite sum only for $t\ge a$. Since $\|v\|=2$, the geometric series with ratios $v\zeta(t)$ and $v\overline{\zeta(t)}$ converge in the coefficient norm. Their product is
\[
   \sum_{p\ge0}v^p\mathcal V_p(t)
      =\frac1{(1-v\zeta(t))(1-v\overline{\zeta(t)})}
      =\frac1{(1-vQ(t))^2+v^2Y(t)^2}.
\]
Omitting $v^2Y(t)^2$ from the denominator gives precisely the conditional generating function of $Z_n^*$.

Since $\|v^p\|=2^p$ and $|\mathcal V_p(t)|\le(p+1)|\zeta(t)|^p$, for $t\ge a$ the tail has norm at most
\[
       \sum_{p>n}(p+1)(2|\zeta(t)|)^p
                  =O\big((n+2)(2M/t)^n\big).
\]
Its contribution is $O(C^n/n!)$ for some constant $C$, since $\mathbb E T^{-n}=1/n!$. For $0<t<a$ and $p\le n$ we have
\[
       t^n2^p|\mathcal V_p(t)|\le(p+1)t^{n-p}(2M)^p
                            \le(p+1)\max\{a,2M\}^n .
\]
Summing over $p$ and integrating against $e^{-t}\,dt/n!$ gives $O(C^n/n!)$ on increasing $C$. The conditional generating function of $Z_n^*$ has norm one, so the contribution of this interval to $P_n^*$ has norm at most $a^{n+1}/(n+1)!$.

For each fixed nonnegative integer $L$ we have, by \cite[(6.12.2)]{temme},
\[
          Q(t)=\sum_{j=0}^L\frac{j!}{t^{j+1}}+O_L(t^{-L-2})
                            \qquad(t\to\infty).                     \tag{5.11}
\]
For $t\ge a$ write $Q=Q(t)$ and $Y=Y(t)$. Subtracting the conditional generating function from the infinite sum gives
\[
 \frac{-v^2Y^2}{(1-vQ)^2\big((1-vQ)^2+v^2Y^2\big)}
   =-v^2Y^2\left(1+\frac{4v}{t}+O(t^{-2})\right).
\]
Indeed, by (5.11) and the geometric series above, each of the two reciprocal factors is $1+2v/t+O(t^{-2})$ in the coefficient norm. Restoring the interval $(0,a)$ in the first two terms costs $O(C^n/n!)$. Since $Y(t)=\pi e^{-t}$, for $n\ge2$ and $j=0,1,2$ we have
\[
 \mathbb E\frac{Y(T)^2}{T^j}
    =\frac{\pi^2}{n!}\int_0^\infty t^{n-j}e^{-3t}\,dt
    =\frac{\pi^2}{3^{n+1}}\frac{3^j}{(n)_j}.
\]
This proves (5.9).

For $0<h<1/3$ the only negative coefficient of $v^2+hv^3$ is that of $u$, namely $-2+3h$. Since the polynomial vanishes at $u=1$, its norm is $4-6h$. Take $h=12/n$ for sufficiently large $n$ and apply the reverse triangle inequality in (5.9) to get the assertion about total variation.

To prove (5.10), put $z=1/t$. By (5.11) the formal expansion of $R(t)$ is $zF$. By (2.2),
\[
       \frac{(zF)^s}{(1+zF)^{s+2}}=z^sA^s(1-zA)^2 .
\]
Truncating the right side at degree $s+L$ gives $R(t)^s/(1+R(t))^{s+2}$ with error $O_{s,L}(t^{-s-L-1})$. This bound holds also for $0<t\le1$ since the conditional probability is bounded. For $n\ge s+L+1$ we may take expectations and use $\mathbb E T^{-j}=1/(n)_j$ for $0\le j\le s+L+1$. This gives (5.10).
\end{proof}

By (5.9) the difference $\Pn(I_n=s)-\mathbb P(Z_n^*=s)$ is asymptotic to $-\pi^2/3^{n+1}$ for $s=0,2$ and to $2\pi^2/3^{n+1}$ for $s=1$. Since the error is exponentially small, (5.10) gives another proof of (3.8) and hence of (3.10).

\medskip
\noindent\emph{Remark on the choice of scale.}
Since $Q'(t)+Q(t)=1/t$, the real solutions of $y'+y=1/t$ on $(0,\infty)$ are $Q(t)+ce^{-t}$, $c\in\mathbb R$. All have the expansion (5.11). Put $R_c(t)=\max\{0,Q(t)+ce^{-t}\}$ and let $P_{n,c}^*$ be the generating function obtained by using $R_c$ in place of $R$. The proof of (5.10) applies without change.

To see how the error depends on $c$, put $v=u-1$ and fix $c\ne0$. For all sufficiently large $t$ both $Q(t)$ and $Q(t)+ce^{-t}$ are positive. For $r$ between them,
\[
       \frac{d}{dr}(1-vr)^{-2}=\frac{2v}{(1-vr)^3}
                       =2v+O_c(1/t)
\]
in the coefficient norm. Integrating from $Q(t)$ to $Q(t)+ce^{-t}$ and taking expectations gives
\[
   P_{n,c}^*-P_n^*=2cv\,\mathbb E e^{-T}
              +O_c\big(\mathbb E(e^{-T}/T)\big)
            =\frac{cv}{2^n}+O_c\left(\frac{2^{-n}}n\right),
\]
since the contribution of any fixed bounded interval is $O_c(C^n/n!)$ as before. Hence by (5.9) and $\|v\|=2$,
\[
                \frac12\|P_n-P_{n,c}^*\|\sim\frac{|c|}{2^n}.
\]

For $n\ge1$, multiplying (5.8) by $n!$ and putting $p=1$ gives Groux's integral for $n!\mu_n$ \cite[A003149, index~$n-1$]{oeis}.

To recover (3.2), observe that $e^{px}\mathcal V_p(x)=\pi^{-1}\operatorname{Im}(\operatorname{Ei}(x)+i\pi)^{p+1}$. Since $\operatorname{Ei}'(x)=e^x/x$, for $p\ge1$ we have
\[
        \frac{d}{dx}\big(e^{px}\mathcal V_p(x)\big)
             =\frac{p+1}{x}e^{px}\mathcal V_{p-1}(x).
\]
Multiply by $x^ne^{-(p+1)x}$ and integrate by parts. For $n,p\ge1$ the boundary term $x^ne^{-x}\mathcal V_p(x)$ vanishes at both ends, since $\mathcal V_p(x)$ grows at most as a power of $|\log x|$ at zero and is bounded at infinity. By (5.8),
\[
    (p+1)n!\mu_{n,p}-n!\mu_{n-1,p}
                        =(p+1)(n-1)!\mu_{n-1,p-1}.
\]
Dividing by $(p+1)n!$ gives the recurrence.

Finally we can recover the asymptotic expansion (3.9) from (5.8). For fixed $p\ge1$, expansion of the imaginary part gives
$\mathcal V_p(x)=(p+1)Q(x)^p+O_p(e^{-2x})$ as $x\to\infty$. In the $p$th power of the expansion (5.11) the products with indices summing to $j$ contribute $[z^j]F^p$ to the coefficient of $x^{-p-j}$. Thus for $x\ge1$,
\[
 \mathcal V_p(x)=(p+1)\sum_{j=0}^L\frac{[z^j]F^p}{x^{p+j}}
                           +O_{p,L}(x^{-p-L-1}).
\]
Multiply by $x^ne^{-x}$ and integrate. For $n>p+L$ the integrated error is $O_{p,L}((n-p-L-1)!)$. Restoring the interval $(0,1)$ in the separate integrals costs $O_{p,L}(1)$, since $\mathcal V_p$ has at worst a power of a logarithm there. For fixed $p,j$ and large $n$ the integral of $x^{n-p-j}e^{-x}$ is $(n-p-j)!$, the number of ways to fill the longest gap in (3.9). The factor $p!/n!$ in (5.8) now gives $(p+1)!(n-p-j)!/n!=(p+1)!/(n)_{p+j}$, proving (3.9).

\pdfbookmark[1]{Disclosure of AI use}{disclosure}
\section*{Disclosure of AI use}
The author used GPT-6.3 Astra (OpenAI) to help check and refine mathematical arguments and revise the exposition. The author claims sole responsibility for the contents of this paper.

\pdfbookmark[1]{References}{bib}


\small
\begin{thebibliography}{99}
\raggedright
\setlength{\itemsep}{2pt plus 1pt minus 0.5pt}

\bibitem{baril}
Baril, Jean-Luc, Classical sequences revisited with permutations avoiding dotted pattern,
\emph{Electron. J. Combin.} \textbf{18} (2011), no.~1, Paper 178.
\href{https://doi.org/10.37236/665}{doi:10.37236/665}.

\bibitem{barry}
Barry, Paul, On a transformation of Riordan moment sequences,
\emph{J. Integer Seq.} \textbf{21} (2018), Article \href{https://cs.uwaterloo.ca/journals/JIS/VOL21/Barry2/barry382.pdf}{18.7.1}.

\bibitem{bender}
Bender, Edward A., An asymptotic expansion for the coefficients of some formal power series,
\emph{J. London Math. Soc.} (2) \textbf{9} (1975), no.~3, 451--458.
\href{https://doi.org/10.1112/jlms/s2-9.3.451}{doi:10.1112/jlms/s2-9.3.451}.

\bibitem{borinsky}
Borinsky, Michael, Generating asymptotics for factorially divergent sequences,
\emph{Electron. J. Combin.} \textbf{25} (2018), no.~4, Paper 4.1.
\href{https://doi.org/10.37236/5999}{doi:10.37236/5999}.

\bibitem{fp}
Fill, James Allen, and Pemantle, Robin, Percolation, first-passage percolation and covering times for Richardson's model on the $n$-cube,
\emph{Ann. Appl. Probab.} \textbf{3} (1993), no.~3, 593--629.
\href{https://doi.org/10.1214/aoap/1177005440}{doi:10.1214/aoap/1177005440}.
Preprint \href{https://arxiv.org/abs/math/0404015}{arXiv:math/0404015}.

\bibitem{fs}
Flajolet, Philippe, and Sedgewick, Robert, \emph{Analytic Combinatorics}, Cambridge University Press, Cambridge, 2009.

\bibitem{giy}
G\"urerk, O\u{g}uz, I\c{s}lak, \"Umit, and Y{\i}ld{\i}z, Mehmet Akif, A study on random permutation graphs, preprint (2019), revised 2021.
\href{https://arxiv.org/abs/1901.06678v2}{arXiv:1901.06678v2}.

\bibitem{ks}
Kim, Jang Soo, and Stanton, Dennis, The combinatorics of associated Laguerre polynomials,
\emph{SIGMA} \textbf{11} (2015), 039, 12~pp.
\href{https://doi.org/10.3842/SIGMA.2015.039}{doi:10.3842/SIGMA.2015.039}.

\bibitem{kz}
Kitaev, Sergey, and Zhang, Philip B., Distributions of mesh patterns of short lengths,
\emph{Adv. in Appl. Math.} \textbf{110} (2019), 1--32.
\href{https://doi.org/10.1016/j.aam.2019.05.005}{doi:10.1016/j.aam.2019.05.005}.

\bibitem{krs}
Krueger, August J., and Soffer, Avy, Dynamics of noncommutative solitons I. Spectral theory and dispersive estimates,
\emph{Ann. Henri Poincar\'e} \textbf{17} (2016), 1181--1208.
\href{https://doi.org/10.1007/s00023-015-0431-z}{doi:10.1007/s00023-015-0431-z}.
Preprint \href{https://arxiv.org/abs/1411.4298}{arXiv:1411.4298}.

\bibitem{letessier}
Letessier, Jean, Some results on co-recursive associated Laguerre and Jacobi polynomials,
\emph{SIAM J. Math. Anal.} \textbf{25} (1994), no.~2, 528--548.
\href{https://doi.org/10.1137/S0036141092228556}{doi:10.1137/S0036141092228556}.
Preprint \href{https://arxiv.org/abs/math/9307217}{arXiv:math/9307217}.

\bibitem{mk}
Martin, R.~J., and Kearney, M.~J., Integral representation of certain combinatorial recurrences,
\emph{Combinatorica} \textbf{35} (2015), no.~3, 309--315.
\href{https://doi.org/10.1007/s00493-014-3183-3}{doi:10.1007/s00493-014-3183-3}.

\bibitem{mn}
Monteil, Thierry, and Nurligareev, Khaydar, Asymptotic probability of irreducibles II: sequence, preprint (2025).
\href{https://arxiv.org/abs/2511.23296}{arXiv:2511.23296}.

\bibitem{oeis}
OEIS Foundation Inc., \emph{The On-Line Encyclopedia of Integer Sequences},
\href{https://oeis.org/A003149}{A003149},
\href{https://oeis.org/A006932}{A006932},
\href{https://oeis.org/A052186}{A052186},
\href{https://oeis.org/A084938}{A084938},
\href{https://oeis.org/A145878}{A145878}, and
\href{https://oeis.org/A256168}{A256168}, \url{https://oeis.org}.

\bibitem{sauzin}
Sauzin, David, Introduction to 1-summability and resurgence, Part II of C.~Mitschi and D.~Sauzin, \emph{Divergent Series, Summability and Resurgence I}, Lecture Notes in Mathematics, Vol.~2153, Springer, Cham, 2016.
\href{https://doi.org/10.1007/978-3-319-28736-2}{doi:10.1007/978-3-319-28736-2}. Preprint
\href{https://arxiv.org/abs/1405.0356}{arXiv:1405.0356}.

\bibitem{stanley}
Stanley, Richard P., \emph{Enumerative Combinatorics}, Vol.~1, 2nd edition, Cambridge Studies in Advanced Mathematics, Vol.~49, Cambridge University Press, Cambridge, 2012.

\bibitem{strehl}
Strehl, Volker, The average number of splitters in a random permutation, unpublished note, June 15, 1994.
\url{https://oeis.org/A003149/a003149.pdf}.

\bibitem{temme}
Temme, Nico M., Exponential, logarithmic, sine, and cosine integrals, Chapter~6 of the
\emph{NIST Digital Library of Mathematical Functions}, \url{https://dlmf.nist.gov/6}.

\bibitem{wilf}
Wilf, Herbert S., \emph{Algorithms and Complexity}, 2nd edition, A K Peters, Natick, MA, 2002.

\end{thebibliography}
\end{document}